\documentclass[11pt]{amsart}
\usepackage[T1]{fontenc}
\usepackage[utf8]{inputenc}
\usepackage{lmodern}
\usepackage{amsmath,amssymb,amsthm,mathtools}
\usepackage{enumitem}
\usepackage[margin=1.05in]{geometry}
\usepackage[hidelinks]{hyperref}
\allowdisplaybreaks[2]
\numberwithin{equation}{section}

\theoremstyle{plain}
\newtheorem{theorem}{Theorem}[section]
\newtheorem{proposition}[theorem]{Proposition}
\newtheorem{lemma}[theorem]{Lemma}
\newtheorem{corollary}[theorem]{Corollary}
\theoremstyle{definition}
\newtheorem{definition}[theorem]{Definition}
\newtheorem{example}[theorem]{Example}
\theoremstyle{remark}
\newtheorem{remark}[theorem]{Remark}

\title[The Douglas property for Cowen--Douglas operators]{The Douglas property for Cowen--Douglas operators}

\author{Shanshan Ji and Zhaolin Yao}
\curraddr[S. Ji]{College of Statistics and Mathematics, Hebei University of Economics and Business, Shijiazhuang, Hebei 050061, China}
\curraddr[Z. Yao]{School of Mathematical Sciences, Hebei Normal University, Shijiazhuang, Hebei, 050024, China}

\email[S. Ji]{jishanshan15@outlook.com, jishanshan@hueb.edu.cn}
\email[Z. Yao]{zyao@hebtu.edu.cn}

\subjclass[2000]{Primary 47B13; Secondary 47B32, 47B37}
\date{}
\keywords{Cowen--Douglas operator, Douglas property, similarity, strong irreducibility, flag structure, weak homogeneity}

\begin{document}

\begin{abstract}
Douglas's open question asks whether multiplication by a finite
Blaschke product of degree \(n\) on the classical Bergman space is
similar to the direct sum of \(n\) copies of multiplication by \(z\).
Jiang and Li answered this question affirmatively.
Analogous results on other analytic function spaces yield, after
taking adjoints, many rank-one Cowen--Douglas operators with the
Douglas property: \(B(T)\sim T^{\oplus\deg B}\) for every
nonconstant finite Blaschke product \(B\).
This paper studies this property in higher rank, with strong
irreducibility excluding nontrivial direct-sum decompositions up
to similarity.
For a parameterized family of rank-two flag extensions on weighted
analytic Hilbert spaces, the Douglas property is shown to be
incompatible with strong irreducibility.
This obstruction motivates a construction of Cowen--Douglas operators
of rank at least two, without imposing flag intertwining relations. The resulting operators all have the Douglas property.
For this family, cumulative matrices give exact criteria for similarity
and strong irreducibility. For Jordan extensions, they also
characterize the strongly reducible cases that are similar to the
direct sum of their original rank-one diagonal blocks.
As an application, a logarithmic family provides uncountably many
pairwise nonsimilar strongly irreducible examples in each such rank.
All these examples have the Douglas property and are weakly
homogeneous, yet none is similar to a homogeneous operator.
\end{abstract}

\maketitle

\section{Introduction}\label{sec:introduction}

Let \(A^2(\mathbb{D})\) denote the classical Bergman space on the
unit disk \(\mathbb{D}\), with normalized area measure, and let
\(M_f\) denote multiplication by an analytic function \(f\).
The even and odd functions form two orthogonal reducing subspaces
for \(M_{z^2}\).
The two restrictions are not unitarily equivalent, but both are
similar to \(M_z\) \cite[Section~2.4]{Douglas2009}.
Thus \(M_{z^2}\sim M_z\oplus M_z\), where \(\sim\) denotes
similarity by a bounded invertible operator.
Grouping the monomials by their degrees modulo \(n\) gives
\(M_{z^n}\sim M_z^{\oplus n}\).
Douglas \cite[Question~6]{Douglas2009} asked whether this conclusion
holds for every finite Blaschke product \(B\) of degree \(n\):
\begin{equation}\label{eq:original-douglas}
 M_B\sim M_z^{\oplus n}.
\end{equation}
His notes record the affirmative answer of Jiang and Li
\cite{JiangLi2007}; see also Guo and Huang \cite{GuoHuang2011}.
Analogous similarity results have been established on weighted
Bergman spaces \cite{JiangZheng2010}, the Dirichlet space
\cite{LiMa2023}, analytic Sobolev spaces \cite{GP2022}, the Sobolev
disk algebra \cite{JiShi2013,WangZhaoJin2009}, and weighted Hardy
spaces of polynomial growth \cite{HouJiang}.

Such similarities connect the analytic factorization of symbols
with operator decomposition.
For example, \(f=h\circ B\) gives
\(M_f\sim M_h^{\oplus\deg B}\) when \(h\) is analytic on a
neighborhood of \(\overline{\mathbb{D}}\).
Together with strongly irreducible decompositions and
\(K_0\)-group methods for commutants \cite{JiangGuoJi2005},
this observation leads to classification results for analytic
Toeplitz operators.
For symbols analytic on a neighborhood of
\(\overline{\mathbb{D}}\), Jiang and Zheng
\cite[Theorem~1.1]{JiangZheng2010} proved that two multiplication
operators on the same weighted Bergman space are similar precisely
when their symbols are compositions of the same analytic function
with finite Blaschke products of equal degree.
Thus the role of Douglas's open question extends beyond the
decomposition of a single multiplication operator.

Since \(M_B=B(M_z)\), analytic functional calculus gives an
operator-theoretic formulation of the question.
A bounded operator \(T\), with
\(\sigma(T)\subseteq\overline{\mathbb{D}}\), has the
\emph{Douglas property} if
\begin{equation}\label{eq:intro-property}
 B(T)\sim T^{\oplus n}
 \qquad\text{for every finite Blaschke product \(B\) of degree \(n\geq1\).}
\end{equation}
This property is preserved by taking adjoints.
The adjoints of the multiplication operators \(M_z\) on the spaces
above belong to \(B_1(\mathbb{D})\), so these results provide many
rank-one Cowen--Douglas examples \cite{CowenDouglas1978}.
These examples motivate the study of the Douglas property in
\(B_r(\mathbb{D})\) for \(r\geq2\).
Here the Cowen--Douglas rank \(r\) and the Blaschke degree \(n\)
play different roles.
To exclude nontrivial direct sums up to similarity, the focus is on
\emph{strongly irreducible} operators, whose commutants contain no
idempotents other than \(0\) and \(I\).
An operator that is not strongly irreducible is called
\emph{strongly reducible}.
Strong irreducibility concerns \(T\) itself, whereas
\eqref{eq:intro-property} requires a decomposition of \(B(T)\).

The flag class \(FB_2(\mathbb{D})\) provides a structured first
case of this higher-rank problem.
Its operators couple two rank-one Cowen--Douglas operators through
a nonzero intertwiner.
Ji, Jiang, Keshari, and Misra \cite{JiJiangKeshariMisra2017}
showed that this class contains all irreducible homogeneous
operators of rank two and that unitary equivalence preserves its
flag decomposition.
The interaction of the two rank-one components can therefore be
studied within a rigid geometric structure.
For a related class defined using topological flag decompositions,
Jiang, Ji, and Keshari established geometric similarity invariants
and a norm-density theorem in the Cowen--Douglas class
\cite{JiangJiKeshari2023}.
Within \(FB_2(\mathbb{D})\), Yang and Ji \cite{YangJi2024}
obtained counterexamples to Douglas's open question under suitable
invariance and weight assumptions.
Their results show that the positive rank-one theory does not
extend to higher rank without additional conditions.
A natural question is therefore: for which classes of
Cowen--Douglas operators does the Douglas property hold, and for
which does it fail?

The first part of this paper studies the compatibility of the
Douglas property with strong irreducibility in rank-two flag
extensions.
Following a conditional obstruction using cyclic decompositions
and commutant \(K_0\)-groups, Theorem~\ref{thm:threshold-classification}
classifies a parameterized family with adjacent power weights.
Within this family, the Douglas property holds precisely for
the strongly reducible operators.
This family lies outside the vanishing-ratio hypothesis of
\cite[Theorem~1.1]{YangJi2024}.

This obstruction motivates a construction without imposing the
flag intertwining relations.
Theorem~\ref{thm:different-weights-douglas} establishes the Douglas
property for a class of triangular extensions in every rank
\(r\geq2\).
Cumulative matrices give exact criteria for similarity and strong
irreducibility. They also determine when the Jordan extensions are
strongly reducible and similar to the direct sum of their original
rank-one diagonal blocks.
As an application, Theorem~\ref{thm:arithmetic-logarithmic-family}
produces uncountably many pairwise nonsimilar strongly irreducible
operators with the Douglas property in each such rank.
These examples show that the incompatibility in the preceding
flag family does not persist throughout the full rank-two class.

The Douglas property is also related to another open problem:
the characterization of weakly homogeneous operators.
The degree-one case of \eqref{eq:intro-property} shows that the
Douglas property implies weak homogeneity.
An operator \(T\) is \emph{weakly homogeneous} if
\(\varphi(T)\sim T\) for every disk automorphism \(\varphi\)
\cite{BagchiMisra2001,ClarkMisra1993}.
This extends homogeneity from unitary equivalence to similarity.
The classification of homogeneous operators has been extensively
studied \cite{KoranyiMisra2008,KoranyiMisra2011}.
Every operator similar to a homogeneous operator is weakly
homogeneous.
The converse fails even in \(B_1(\mathbb{D})\): the adjoint of the
Dirichlet shift is weakly homogeneous but is not similar to any
homogeneous operator \cite[Corollary~3.10]{Ghara2020}.
To our knowledge, even for unilateral weighted shifts, a complete
characterization of weak homogeneity directly in terms of the
weight sequence is not known.
Ghara obtained a criterion in terms of bounded invertible weighted
composition operators \cite[Proposition~2.8]{Ghara2020}.
Motivated by polynomial growth in geometric group theory, Hou and
Jiang established a sufficient condition for weak homogeneity
through polynomial growth of the underlying weighted Hardy space
\cite[Theorem~2.1]{HouJiang}.
Ghara also constructed strongly irreducible weakly homogeneous
operators in \(FB_2(\mathbb{D})\) that are not similar to any
homogeneous operator \cite{Ghara2020}.
For the flag family in Theorem~\ref{thm:threshold-classification},
weak homogeneity, the Douglas property, and strong reducibility
are equivalent.
The strongly irreducible logarithmic examples in
Theorem~\ref{thm:arithmetic-logarithmic-family} are weakly homogeneous
in every rank \(r\geq2\), yet none is similar to a homogeneous
operator.
They satisfy the full Douglas property, including the direct-sum
similarities for all higher Blaschke degrees.

The paper is organized as follows.
Section~\ref{sec:preliminaries} collects the preliminaries.
Section~\ref{sec:flag-analysis} studies rank-two flag extensions
and identifies a family in which strong irreducibility forces
failure of the Douglas property.
Section~\ref{sec:higher-rank} develops higher-rank constructions,
establishes criteria for similarity, strong reducibility, and
decomposition into rank-one summands, and produces logarithmic
families of strongly irreducible operators for which the
Douglas property holds.

\section{Preliminaries}\label{sec:preliminaries}

All Hilbert spaces are complex and separable. We write
$\mathcal{L}(\mathcal{H},\mathcal{K})$ for the bounded operators from
$\mathcal{H}$ to $\mathcal{K}$, and
$\mathcal{L}(\mathcal{H})=\mathcal{L}(\mathcal{H},\mathcal{H})$.
For a bounded operator
$A$, let
\[
 \{A\}'=\{X\in\mathcal{L}(\mathcal{H}):XA=AX\},
 \qquad
 A^{\oplus n}=\underbrace{A\oplus\cdots\oplus A}_{n\text{ summands}}.
\]
An operator is \emph{strongly irreducible} if its commutant contains no
idempotents other than $0$ and $I$
\cite{Gilfeather1972,JiangSun2006}.
Otherwise, it is called \emph{strongly reducible}.
Equivalently, an operator is strongly reducible if and only if it is
similar to a direct sum of two operators acting on nonzero Hilbert spaces.
Strong irreducibility is stronger than the absence of nontrivial
reducing subspaces.
Irreducibility alone need not be preserved by similarity.
Strong irreducibility excludes nontrivial direct-sum decompositions
throughout the similarity class and is therefore the relevant
condition for the decompositions considered here.

The notation $H^2(\mathbb{D})$ denotes the usual Hardy space, and
$H^\infty(\mathbb{D})$ denotes the algebra of bounded analytic
functions on the disk. For analytic function Hilbert spaces
$\mathcal{H}$ and $\mathcal{K}$, write
$\operatorname{Mult}(\mathcal{H},\mathcal{K})$ for the analytic
functions $f$ for which $M_f:\mathcal{H}\to\mathcal{K}$,
$M_fu=fu$, is bounded, and set
$\operatorname{Mult}(\mathcal{H})=
\operatorname{Mult}(\mathcal{H},\mathcal{H})$.
We now introduce the main objects of our study.

\begin{definition}\cite{CowenDouglas1978}\label{def:CD}
Let $\Omega\subseteq\mathbb{C}$ be a connected open set and let $m\geq1$.
A bounded operator $T$ belongs to $B_m(\Omega)$ if, for every
$w\in\Omega$,
\[
 \operatorname{Ran}(T-wI)=\mathcal{H},\qquad
 \dim\ker(T-wI)=m,
 \qquad
 \overline{\operatorname{span}}
 \{\ker(T-wI):w\in\Omega\}=\mathcal{H}.
\]
In particular, $\Omega\subseteq\sigma(T)$.
\end{definition}

We use the term \emph{rank} for $m$, following
\cite{CowenDouglas1978}. Throughout statements involving all finite
Blaschke products we impose $\sigma(T)\subseteq\overline{\mathbb{D}}$;
for $T\in B_m(\mathbb{D})$ this gives
$\sigma(T)=\overline{\mathbb{D}}$.
Extending Douglas's open question to bounded operators on general
Hilbert spaces leads to the following property.

\begin{definition}\label{def:Douglas}
A bounded operator $T$ with
$\sigma(T)\subseteq\overline{\mathbb{D}}$ has the Douglas property if
\[
 B(T)\sim T^{\oplus n}
\]
for every integer $n\geq1$ and every function
\[
 B(z)=\xi\prod_{j=1}^n\frac{z-a_j}{1-\overline{a_j}z},
 \qquad |\xi|=1,\quad a_j\in\mathbb{D}.
\]
Zeros are counted with multiplicity.
\end{definition}

A bounded operator $T$ with $\sigma(T)\subseteq\overline{\mathbb{D}}$
is \emph{weakly homogeneous} if $\varphi(T)\sim T$ for every
automorphism $\varphi$ of $\mathbb{D}$
\cite{BagchiMisra2001,ClarkMisra1993}. Since degree-one Blaschke
products are precisely these automorphisms, the Douglas property
implies weak homogeneity and, in particular, $\omega T\sim T$ for
every $|\omega|=1$. Taking $B(z)=z^n$ gives
$T^n\sim T^{\oplus n}$. No uniform bound on the implementing
similarities as $B$ varies is part of the definition.

\begin{lemma}\label{lem:permanence}
The Douglas property is invariant under similarity and adjoints, and
is preserved by finite direct sums. Strong reducibility and strong
irreducibility are invariant under similarity and adjoints.
\end{lemma}

\begin{proof}
Analytic functional calculus respects similarity and direct sums.
For adjoints use $B(T^*)=B^\#(T)^*$ and the fact that $B^\#$ is a
finite Blaschke product of the same degree. Conjugation by an invertible
operator carries commuting idempotents to commuting idempotents, as
does taking adjoints.
\end{proof}

\begin{lemma}\label{lem:triangular-CD}
Suppose $T_i\in B_{m_i}(\mathbb{D})$ for $i=1,2$ and
$S\in\mathcal{L}(\mathcal{H}_2,\mathcal{H}_1)$. Then
\[
 T=\begin{pmatrix}T_1&S\\0&T_2\end{pmatrix}
 \in B_{m_1+m_2}(\mathbb{D}).
\]
If $\sigma(T_i)=\overline{\mathbb{D}}$ for $i=1,2$, then
$\sigma(T)=\overline{\mathbb{D}}$.
\end{lemma}

\begin{proof}
Surjectivity of $T-wI$ follows by solving the second coordinate first.
The second-coordinate projection gives an exact sequence
\[
 0\longrightarrow\ker(T_1-wI)
 \longrightarrow\ker(T-wI)
 \longrightarrow\ker(T_2-wI)\longrightarrow0,
\]
so the kernel has dimension $m_1+m_2$. If $(x,y)$ is orthogonal to
all these kernels, vectors of the form $(u,0)$ first give $x=0$.
Every $v\in\ker(T_2-wI)$ lifts to some $(u,v)\in\ker(T-wI)$,
and hence $y=0$. This proves the spanning condition. Outside
$\overline{\mathbb{D}}$ both diagonal resolvents exist, so the
triangular resolvent exists as well. The reverse spectral inclusion
follows from $\mathbb{D}\subseteq\sigma(T)$ and closedness of the
spectrum.
\end{proof}

\begin{definition}\cite{JiJiangKeshariMisra2017}\label{def:flag}
An operator belongs to $FB_2(\mathbb{D})$ if it admits an orthogonal
decomposition for which
\[
 T=\begin{pmatrix}T_1&S\\0&T_2\end{pmatrix},
 \qquad T_i\in B_1(\mathbb{D}),\quad S\neq0,
 \quad T_1S=ST_2.
\]
For such diagonal blocks the Rosenblum operator is
\[
 \sigma_{T_1,T_2}(X)=T_1X-XT_2,
 \qquad X\in\mathcal{L}(\mathcal{H}_2,\mathcal{H}_1).
\]
\end{definition}

We use the following two established results. The flag criterion
\cite[Proposition~2.22]{JiJiangKeshariMisra2017} states that
\begin{equation}\label{eq:flag-SI}
 \begin{pmatrix}T_1&S\\0&T_2\end{pmatrix}
 \text{ is strongly irreducible}
 \quad\Longleftrightarrow\quad
 S\notin\operatorname{Ran}\sigma_{T_1,T_2}.
\end{equation}
Thus strong reducibility in $FB_2(\mathbb{D})$ is equivalent to
$S\in\operatorname{Ran}\sigma_{T_1,T_2}$, and hence to
similarity to $T_1\oplus T_2$.
The commutant $K_0$-group theorem of Jiang, Guo, and Ji
\cite{JiangGuoJi2005} implies that, for pairwise nonsimilar
strongly irreducible Cowen--Douglas operators $A_1,\ldots,A_s$ and
positive integers $r_1,\ldots,r_s$,
\begin{equation}\label{eq:K0-tool}
 K_0\!\left(
 \left\{\bigoplus_{j=1}^s A_j^{\oplus r_j}\right\}'\right)
 \cong\mathbb{Z}^s.
\end{equation}
Here $K_0$ is the Grothendieck group of stable idempotent classes of
the unital Banach algebra in question. The ranks of the $A_j$ need
not equal one. Similar operators have isomorphic commutants by
conjugation, and therefore isomorphic $K_0$-groups.

For later use, we recall the weighted Hardy spaces considered in
\cite[Section~1]{HouJiang}.
If $\beta(k)>0$ and $\beta(0)=1$, let
\begin{equation}\label{eq:weighted-space-prelim}
 \mathcal{H}_\beta=
 \left\{f(z)=\sum_{k\geq0}a_kz^k:
        \|f\|_\beta^2=
        \sum_{k\geq0}|a_k|^2\beta(k)^2<\infty\right\}.
\end{equation}
The following standard properties will be used below.

\begin{lemma}\cite{HouJiang}\label{lem:weighted-rank-one}
If $\beta(k+1)/\beta(k)\to1$, then $\mathcal{H}_\beta$ is a
Hilbert space of analytic functions with bounded point evaluations,
$M_z$ is bounded, and $M_z^*\in B_1(\mathbb{D})$ with spectrum
$\overline{\mathbb{D}}$. Relative to
$e_k=z^k/\beta(k)$,
\[
 M_ze_k=v_ke_{k+1},\qquad
 v_k=\frac{\beta(k+1)}{\beta(k)}.
\]
Moreover, $\operatorname{Ran}M_z^k$ consists of functions whose
first $k$ Taylor coefficients vanish.
\end{lemma}

For the Cowen--Douglas assertion, apply the cited backward-shift
result to the reciprocal weights: the unitary map from
$\mathcal{H}_\beta$ onto $\mathcal{H}_{1/\beta}$ determined by
$z^k/\beta(k)\mapsto\beta(k)z^k$ identifies $M_z^*$ with the
coefficient backward shift on $\mathcal{H}_{1/\beta}$.
The range assertion follows by dividing the Taylor series by
$z^k$, since $\inf_{j\geq0}\beta(j+1)/\beta(j)>0$.

\section{The Douglas property and strong reducibility in the flag class}
\label{sec:flag-analysis}

In this section, we focus on the Douglas property of rank-two
Cowen--Douglas operators with a flag structure.
We first examine how flag structure and the choice of diagonal
spaces can prevent the Douglas property from coexisting with
strong irreducibility in rank two.
The first argument is a conditional obstruction detected by cyclic
decompositions and the \(K_0\)-group of the commutant.
The second gives a complete classification for a family of adjacent
power weights: the Douglas property holds precisely for the
strongly reducible members. The two arguments apply in different
weight regimes, and their conclusions concern the stated flag families.
These obstructions motivate the construction in the full
Cowen--Douglas classes in Section~\ref{sec:higher-rank}.

\subsection{A cyclic decomposition obstruction}
\label{sec:cyclic-obstruction}

Let $\mathcal{H}_1,\mathcal{H}_2$ be Hilbert spaces of analytic
functions on $\mathbb{D}$. Assume that the multiplication operators
$M_z^{(i)}$ are bounded, that
$A_i=(M_z^{(i)})^*\in B_1(\mathbb{D})$, and that
$\sigma(A_i)=\overline{\mathbb{D}}$.
Write $M_f:\mathcal{H}_1\to\mathcal{H}_2$ for the bounded
multiplication operator $u\mapsto fu$, and put
\[
 T_f=\begin{pmatrix}A_1&M_f^*\\0&A_2\end{pmatrix}.
\]
The notation $M_1$ denotes the inclusion between the two spaces,
whereas $M_z^{(i)}$ acts on a single space. Assume $M_1$ and $M_z$
are nonzero and bounded. We impose the following conditions for a
fixed integer $n\geq2$.

\begin{enumerate}[label=(F\arabic*),leftmargin=*]
\item\label{hyp:F1}
$\ker\sigma_{A_1,A_2}\cap
\operatorname{Ran}\sigma_{A_1,A_2}=\{0\}$.
\item\label{hyp:F2}
There are orthogonal decompositions
$\mathcal{H}_i=\bigoplus_{j=0}^{n-1}\mathcal{H}_{i,j}$ and bounded
isomorphisms $X_{i,j}:\mathcal{H}_i\to\mathcal{H}_{i,j}$ satisfying
$(M_z^{(i)})^nX_{i,j}=X_{i,j}M_z^{(i)}$ for $i=1,2$ and $0\leq j<n$,
together with
\begin{equation}\label{eq:cyclic-couplings}
M_{z^{n-1}}X_{1,0}=X_{2,n-1}M_1,\qquad
M_{z^{n-1}}X_{1,j}=X_{2,j-1}M_z\quad(1\leq j<n).
\end{equation}
These are equalities in the full target space, not merely after
projection onto one summand.
\item\label{hyp:F3}
For the nonzero admissible symbols $f$ and $g$,
$T_f\sim T_g$ implies $f=g u_1u_2$, where
$u_i$ and $u_i^{-1}$ are multipliers of $\mathcal{H}_i$.
\end{enumerate}

The last assumption is a similarity rigidity hypothesis. In
particular, it must be verified when the result is applied to a
new pair of spaces. The full identities in \ref{hyp:F2} include
the range conditions needed to decompose the off-diagonal block.

\begin{proposition}\label{prop:cyclic-obstruction}
Under \ref{hyp:F1}--\ref{hyp:F3}, the operators $T_1$ and $T_z$
are strongly irreducible and nonsimilar, and
\[
 T_1^n\sim T_1\oplus T_z^{\oplus(n-1)}.
\]
Consequently $T_1$ does not have the Douglas property.
\end{proposition}

\begin{proof}
The identity $M_fM_z^{(1)}=M_z^{(2)}M_f$ gives
$A_1M_f^*=M_f^*A_2$.
By \ref{hyp:F1} and \eqref{eq:flag-SI}, $T_1$ and $T_z$ are strongly
irreducible. If they were similar, \ref{hyp:F3} would imply
$1=z u_1u_2$, which is impossible at $z=0$.

For the decomposition, write
\[
 (T_1^*)^n=
 \begin{pmatrix}(M_z^{(1)})^n&0\\
 nM_{z^{n-1}}&(M_z^{(2)})^n\end{pmatrix}.
\]
Conjugating by $\operatorname{diag}(I,n^{-1}I)$ removes the factor
$n$ in the lower-left corner. The resulting operator $R$ preserves
each of the mutually orthogonal spaces
\[
 \mathcal{K}_0=\mathcal{H}_{1,0}\oplus\mathcal{H}_{2,n-1},
 \qquad
 \mathcal{K}_j=\mathcal{H}_{1,j}\oplus\mathcal{H}_{2,j-1}
 \quad(1\leq j<n).
\]
They exhaust $\mathcal{H}_1\oplus\mathcal{H}_2$.
The diagonal maps $X_{1,0}\oplus X_{2,n-1}$ and
$X_{1,j}\oplus X_{2,j-1}$, together with
the intertwining identities in \ref{hyp:F2}, show that
\[
 R|_{\mathcal{K}_0}\sim T_1^*,\qquad
 R|_{\mathcal{K}_j}\sim T_z^*\quad(1\leq j<n).
\]
Taking adjoints gives the asserted decomposition.

Equation~\eqref{eq:K0-tool} now gives
\[
 K_0(\{T_1^n\}')\cong\mathbb{Z}^2,
 \qquad
 K_0(\{T_1^{\oplus n}\}')\cong\mathbb{Z}.
\]
The groups have different ranks, so $T_1^n\not\sim T_1^{\oplus n}$.
The product $B(z)=z^n$ therefore disproves the Douglas property.
\end{proof}

\begin{corollary}\label{cor:invertible-multiplier}
Under the preceding hypotheses, suppose that $h$ and $h^{-1}$ are
multipliers of $\mathcal{H}_2$. Then $T_h$ is strongly irreducible
and does not have the Douglas property.
\end{corollary}

\begin{proof}
Write $M_h^{(2)}$ for multiplication by $h$ on $\mathcal{H}_2$.
Then multiplication by $h$ from $\mathcal{H}_1$ to $\mathcal{H}_2$
is given by $M_h=M_h^{(2)}M_1$.
The bounded invertible operator
$Y=\operatorname{diag}(I,(M_h^{(2)})^*)$ satisfies
$YT_hY^{-1}=T_1$. Apply Proposition~\ref{prop:cyclic-obstruction}
and Lemma~\ref{lem:permanence}.
\end{proof}

This criterion is a sufficient obstruction.
This obstruction concerns the higher-degree product $B(z)=z^n$;
by itself it does not exclude weak homogeneity. We next treat
adjacent power weights for which the degree-one condition is
already decisive.
\subsection{Adjacent power weights and the commutator equation}
\label{sec:threshold}

For $\tau\geq0$, consider the coefficient Hilbert spaces
\begin{equation}\label{eq:threshold-spaces}
\begin{aligned}
\mathcal{H}_{1,\tau}
 &=\left\{u(z)=\sum_{k\geq0}a_kz^k:
       \sum_{k\geq0}(k+1)^{2-\tau}|a_k|^2<\infty\right\},\\
\mathcal{H}_{2,\tau}
 &=\left\{u(z)=\sum_{k\geq0}a_kz^k:
       \sum_{k\geq0}(k+1)^{-\tau}|a_k|^2<\infty\right\}.
\end{aligned}
\end{equation}
Their norms are the indicated coefficient norms, denoted by
$\|\cdot\|_{1,\tau}$ and $\|\cdot\|_{2,\tau}$.
The case $\tau=0$ is the order-one analytic Hardy--Sobolev space
paired with $H^2(\mathbb{D})$; in particular,
$\|u\|_{1,0}^2\asymp\|u\|_{H^2}^2+\|u'\|_{H^2}^2$.
When $\tau=1$, the two spaces are the Dirichlet space and the
classical Bergman space, respectively.

For $\tau>0$, the beta-integral formula for monomial norms gives
\[
\|u\|_{2,\tau}^2\asymp
\int_{\mathbb{D}}|u(z)|^2(1-|z|^2)^{\tau-1}\,dA(z),
\]
where $dA$ is normalized area measure and the constants may depend
on $\tau$. Consequently, for every $\tau\geq0$,
$\operatorname{Mult}(\mathcal{H}_{2,\tau})=H^\infty(\mathbb{D})$.
Indeed, bounded analytic functions act boundedly by the integral
norm, or by the Hardy norm when $\tau=0$, and the reverse inclusion
follows by applying the adjoint of a multiplication operator to
reproducing kernels.

Write $M_z^{(i,\tau)}u=zu$ on $\mathcal{H}_{i,\tau}$ and
$A_{i,\tau}=(M_z^{(i,\tau)})^*$.
The notation
$\operatorname{Mult}(\mathcal{H}_{1,\tau},\mathcal{H}_{2,\tau})$
means the holomorphic functions $h$ for which multiplication
$M_hu=hu$ is bounded from $\mathcal{H}_{1,\tau}$ to
$\mathcal{H}_{2,\tau}$.
For such an $h$, define
\begin{equation}\label{eq:threshold-operator}
T_{\tau,h}=
\begin{pmatrix}A_{1,\tau}&M_h^*\\0&A_{2,\tau}\end{pmatrix}.
\end{equation}
This family depends on both the weight parameter $\tau$ and the
symbol $h$. Throughout the auxiliary lemmas, $\tau$ is fixed and we
write $\mathcal{H}_i$, $M_z^{(i)}$, $A_i$, $T_h$, and $\|\cdot\|_i$
for the corresponding spaces, operators, and norms.
The multiplication operator by $a$ on a single space
$\mathcal{H}_i$ is written $M_a^{(i)}$.

The admissible symbol class is explicit on a substantial parameter
range:
\begin{equation}\label{eq:threshold-symbol-class}
\operatorname{Mult}(\mathcal{H}_{1,\tau},\mathcal{H}_{2,\tau})
=\mathcal{H}_{2,\tau}\qquad(0\leq\tau<1).
\end{equation}
In fact, Cauchy--Schwarz gives
\begin{equation}\label{eq:threshold-embedding}
\|u\|_\infty
\leq\left(\sum_{k\geq0}(k+1)^{\tau-2}\right)^{1/2}
       \|u\|_{1,\tau}\qquad(0\leq\tau<1).
\end{equation}
The Hardy or weighted Bergman norm of the target then proves
sufficiency in \eqref{eq:threshold-symbol-class}; necessity follows
by applying $M_h$ to $1$.
For all $\tau\geq0$, including $\tau\geq1$, one still has
\[
H^2(\mathbb{D})\subseteq
\operatorname{Mult}(\mathcal{H}_{1,\tau},\mathcal{H}_{2,\tau}).
\]
To verify this, write $h(z)=\sum_{j\geq0}b_jz^j$. The normalized
monomials of the source satisfy
\[
\sum_{k\geq0}\frac{\|hz^k\|_{2,\tau}^2}{(k+1)^{2-\tau}}
=\sum_{j,k\geq0}|b_j|^2
       \frac{(k+1)^{\tau-2}}{(j+k+1)^\tau}
\leq\left(\sum_{k\geq0}(k+1)^{-2}\right)\|h\|_{H^2}^2.
\]
This gives a bounded multiplication operator, first on polynomials
and then by density. We do not assert
\eqref{eq:threshold-symbol-class} for $\tau\geq1$.

The maps $Du=u'$ and $(Vu)(z)=\int_0^z u(\zeta)\,d\zeta$ are bounded
from $\mathcal{H}_1$ to $\mathcal{H}_2$ and from $\mathcal{H}_2$ to
$\mathcal{H}_1$, respectively, and $DV=I$.
For example, the squared norm ratio for differentiation on $z^k$ is
$(k/(k+1))^{2-\tau}$, $k\geq1$, which is bounded for fixed $\tau$.
Also $M_hM_z^{(1)}=M_z^{(2)}M_h$.
Lemma~\ref{lem:weighted-rank-one} therefore shows that
$T_{\tau,h}\in FB_2(\mathbb{D})$ for $h\ne0$, and that its spectrum
is $\overline{\mathbb{D}}$.

The coefficient weights are
$\alpha(k)=(k+1)^{1-\tau/2}$ and $\beta(k)=(k+1)^{-\tau/2}$, so
\[
\lim_{k\to\infty}\frac{\alpha(k)}{k\beta(k)}=1.
\]
These pairs are outside the vanishing-ratio hypothesis of
\cite[Theorem~1.1]{YangJi2024}. They form a specified part of the
endpoint line $\lambda-\mu=1$ in the power-weight scale of
\cite[Corollary~6.1]{YangJi2024}; no assertion about all weight
pairs with a nonzero limiting ratio is intended.
Moreover, $DM_z^{(1)}-M_z^{(2)}D=M_1$, so
$0\ne M_1^*\in\ker\sigma_{A_1,A_2}\cap
\operatorname{Ran}\sigma_{A_1,A_2}$.
Thus the separation assumption \ref{hyp:F1} does not hold here.

Ghara \cite[Lemma~3.7]{Ghara2020} describes the differential
form of bounded solutions to a more general intertwining equation.
The next lemma addresses a different question: it gives a necessary
and sufficient condition on the symbol $f$ for the commutator equation
below to admit a bounded solution between the present spaces.

\begin{lemma}\label{lem:threshold-commutator}
Let $\tau\geq0$ and
$f\in\operatorname{Mult}(\mathcal{H}_1,\mathcal{H}_2)$.
A bounded operator $R:\mathcal{H}_1\to\mathcal{H}_2$ satisfying
\begin{equation}\label{eq:threshold-commutator}
RM_z^{(1)}-M_z^{(2)}R=M_f
\end{equation}
exists if and only if $f\in H^\infty(\mathbb{D})$.
In this case one may take $Ru=fu'$.
\end{lemma}

\begin{proof}
Put $q=R1$. Induction in \eqref{eq:threshold-commutator} gives
$Rz^k=z^kq+kz^{k-1}f$.
Polynomial density and continuity of point and derivative evaluations
imply
\[
Ru=fu'+qu\qquad(u\in\mathcal{H}_1).
\]
In particular, if $u(w)=0$, then
\begin{equation}\label{eq:restricted-derivative-bound}
|f(w)|\,|u'(w)|
\leq \|R\|\,\|u\|_1 K_2(w,w)^{1/2},
\end{equation}
where $K_2$ is the reproducing kernel of the target.

First suppose $0\leq\tau<1$.
Since $q\in\mathcal{H}_2$, \eqref{eq:threshold-symbol-class}
makes $M_q:\mathcal{H}_1\to\mathcal{H}_2$ bounded.
Thus $(R-M_q)V$ is bounded on $\mathcal{H}_2$ and equals
multiplication by $f$ on polynomials. Consequently
$f\in\operatorname{Mult}(\mathcal{H}_2)=H^\infty$.

For $\tau>1$, put $\lambda=\tau-1$.
Let $\mathcal{H}^{(\lambda)}$ denote the standard kernel space with
$K^{(\lambda)}(z,w)=(1-z\overline w)^{-\lambda}$.
Its monomial norms satisfy
\[
\|z^k\|_{\mathcal{H}^{(\lambda)}}^2
=\frac{\Gamma(\lambda)k!}{\Gamma(k+\lambda)}
\asymp(k+1)^{1-\lambda}.
\]
The identity maps therefore identify $\mathcal{H}_1,\mathcal{H}_2$
with $\mathcal{H}^{(\lambda)},\mathcal{H}^{(\lambda+2)}$,
respectively, with equivalent norms.
The same pointwise operator $R$ is bounded between these standard
spaces. Orthogonally projecting the derivative reproducing vector
off the point-evaluation vector shows that the squared norm of
$u\mapsto u'(w)$ on $\{u:u(w)=0\}\subset\mathcal{H}^{(\lambda)}$ is
\[
\partial_w\partial_{\overline w}K^{(\lambda)}(w,w)
-\frac{|\partial_wK^{(\lambda)}(w,w)|^2}{K^{(\lambda)}(w,w)}
=\lambda(1-|w|^2)^{-\lambda-2}.
\]
The squared norm of target point evaluation is
$(1-|w|^2)^{-\lambda-2}$.
Taking the supremum in \eqref{eq:restricted-derivative-bound},
with these equivalent norms, gives
$|f(w)|\leq C_\tau\|R\|$ on $\mathbb{D}$.

It remains to treat $\tau=1$.
Write $t=|w|^2$, $L(t)=-\log(1-t)$, and $a(t)=L(t)/t$,
with its continuous value at zero.
Here the source diagonal kernel is $a(t)$ and the target kernel is
$(1-t)^{-2}$. The same projection calculation gives the squared
norm of restricted derivative evaluation as
\[
a'(t)+ta''(t)-\frac{t\,a'(t)^2}{a(t)}
=\frac1{(1-t)^2}\left(\frac1t-\frac1{L(t)}\right).
\]
The expression in parentheses has limit $1/2$ at zero.
Jensen's inequality gives
$L(t)=\int_0^t(1-x)^{-1}\,dx\geq2t/(2-t)$, so this expression is
at least $1/2$ throughout $[0,1)$.
Equation~\eqref{eq:restricted-derivative-bound} now yields
$|f(w)|\leq\sqrt2\|R\|$.

Conversely, if $f\in H^\infty$, then
$R=M_f^{(2)}D$ is bounded because
$\operatorname{Mult}(\mathcal{H}_2)=H^\infty$.
The product rule verifies \eqref{eq:threshold-commutator}.
\end{proof}

The commutator criterion above turns the upper-triangular
intertwining framework into an explicit condition on the symbols
for the present spaces.

\begin{lemma}\label{lem:threshold-similarity}
For $h,g\in\operatorname{Mult}(\mathcal{H}_1,\mathcal{H}_2)$,
the operators $T_h$ and $T_g$ are similar if and only if there
are functions $a,b$ such that
\begin{equation}\label{eq:threshold-similarity-condition}
a,a^{-1}\in\operatorname{Mult}(\mathcal{H}_1),\qquad
b,b^{-1}\in H^\infty(\mathbb{D}),\qquad
ah-bg\in H^\infty(\mathbb{D}).
\end{equation}
\end{lemma}

\begin{proof}
There is no nonzero bounded operator $L:\mathcal{H}_2\to
\mathcal{H}_1$ with $LM_z^{(2)}=M_z^{(1)}L$.
Indeed, with $v=L1$ one has $Lz^k=z^kv$.
If the $j$th Taylor coefficient $v_j$ is nonzero, then
\[
\frac{\|Lz^k\|_1}{\|z^k\|_2}
\geq |v_j|(k+j+1)^{1-\tau/2}(k+1)^{\tau/2}
\longrightarrow\infty,
\]
contradicting boundedness.

If $XT_h=T_gX$ with $X$ invertible, the lower-left block equation
applied to $X_{21}^*$ gives $X_{21}=0$.
The same argument applies to $X^{-1}$.
Both diagonal blocks are therefore invertible, and the diagonal
intertwining equations give
$X_{11}^*=M_a^{(1)}$, $X_{22}^*=M_b^{(2)}$.
Here a bounded operator commuting with multiplication by $z$
is multiplication by its value at $1$, by polynomial density.
Applying the same observation to the inverses gives the first two
conditions in \eqref{eq:threshold-similarity-condition}.
Both $a$ and $a^{-1}$ are bounded analytic functions, as follows
by applying the adjoints of the corresponding multiplication
operators to reproducing kernels.
Also $ah-bg$ is a cross-space multiplier, since
$M_{ah}=M_hM_a^{(1)}$ and $M_{bg}=M_b^{(2)}M_g$.
The remaining block equation, with $R=X_{12}^*$, is
\[
RM_z^{(1)}-M_z^{(2)}R=M_{ah-bg}.
\]
Lemma~\ref{lem:threshold-commutator} proves necessity.

Conversely, if \eqref{eq:threshold-similarity-condition} holds,
put $Ru=(ah-bg)u'$ and
$X=\left(\begin{smallmatrix}(M_a^{(1)})^*&R^*\\
0&(M_b^{(2)})^*\end{smallmatrix}\right)$.
The commutator identity gives $XT_h=T_gX$, and the invertible
diagonal blocks make $X$ invertible.
\end{proof}

\begin{lemma}\label{lem:threshold-rotation}
Let $h\in\operatorname{Hol}(\mathbb{D})$.
Suppose that, for every $\omega\in\partial\mathbb{D}$, there is
$C_\omega>0$ such that
\begin{equation}\label{eq:threshold-rotation-bound}
|h(\omega z)|\leq C_\omega(1+|h(z)|)\qquad(z\in\mathbb{D}).
\end{equation}
Then $h\in H^\infty(\mathbb{D})$.
\end{lemma}

\begin{proof}
Put $F(z)=1+|h(z)|$, enlarging the constants so that
$F(\omega z)\leq C_\omega F(z)$.
For integers $m\geq1$, let
\[
E_m=\{\omega\in\partial\mathbb{D}:
F(\omega z)\leq mF(z),\
F(\omega^{-1}z)\leq mF(z)\text{ for all }z\in\mathbb{D}\}.
\]
These sets are closed and cover the circle.
By the Baire category theorem, some $E_m$ contains a nonempty
open arc $I$. On the neighborhood $II^{-1}$ of $1$, the comparison
constant can therefore be chosen as $m^2$.
Finitely many translates of this neighborhood cover the circle;
applying \eqref{eq:threshold-rotation-bound} to their finitely many
centers gives a constant $C$ valid for every rotation. Hence
\[
1+\max_{|z|=r}|h(z)|
\leq C\left(1+\min_{|z|=r}|h(z)|\right)\qquad(0<r<1).
\]
If $h\not\equiv0$ has infinitely many zeros, their moduli have a
subsequence tending to $1$. The displayed inequality bounds $h$
on the corresponding circles, and the maximum modulus principle
gives $h\in H^\infty$.
If there are only finitely many zeros, write $h=Pg$, where $P$ is
a polynomial and $g$ is holomorphic and zero-free on $\mathbb{D}$.
The mean-value property for $\log|g|$ implies
$\min_{|z|=r}|g(z)|\leq|g(0)|$.
Thus $\min_{|z|=r}|h(z)|\leq\|P\|_\infty|g(0)|$, and the same
inequality again gives a uniform bound for $h$.
The case $h=0$ is immediate.
\end{proof}
\begin{lemma}\label{lem:threshold-diagonal}
For every $\tau\geq0$, both $A_{1,\tau}$ and $A_{2,\tau}$ haventhe Douglas property.
\end{lemma}
\begin{proof}
For a coefficient weight $\beta(k)=(k+1)^s$, the adjacent ratios
$v_k=\beta(k+1)/\beta(k)$ satisfy
$\sup_k(k+1)|v_k-1|<\infty$.
Both spaces in \eqref{eq:threshold-spaces} are therefore
polynomial-growth weighted Hardy spaces.
By \cite[Theorem~2.3]{HouJiang}, multiplication by any finite
Blaschke product $B$ of degree $n$ is similar to $n$ copies of
multiplication by $z$ on each space.
Apply this assertion to
$B^\#(z)=\overline{B(\overline z)}$ and take adjoints.
\end{proof}

\subsection{Classification and distinct parameter families}
\label{subsec:flag-classification}

The preceding lemmas give a classification for all $\tau\geq0$.
In particular, the original Hardy--Sobolev/Hardy model is the
single parameter value $\tau=0$ in this family.

\begin{theorem}\label{thm:threshold-classification}
Let $\tau\geq0$ and
$0\ne h\in\operatorname{Mult}(\mathcal{H}_{1,\tau},
\mathcal{H}_{2,\tau})$.
For $T_{\tau,h}$ in \eqref{eq:threshold-operator}, the following
conditions are equivalent:
\begin{enumerate}[label=\textup{(\roman*)}]
\item $T_{\tau,h}$ has the Douglas property;
\item $T_{\tau,h}$ is weakly homogeneous;
\item $\omega T_{\tau,h}\sim T_{\tau,h}$ for every
      $\omega\in\partial\mathbb{D}$;
\item $h\in H^\infty(\mathbb{D})$;
\item $T_{\tau,h}\sim A_{1,\tau}\oplus A_{2,\tau}$;
\item $T_{\tau,h}$ is strongly reducible.
\end{enumerate}
Moreover, $T_{\tau,h}$ is strongly irreducible if and only if
$h\notin H^\infty(\mathbb{D})$.
\end{theorem}

\begin{proof}
Fix $\tau$ and suppress it in the notation.
The implications \textup{(i)}$\Rightarrow$\textup{(ii)}
$\Rightarrow$\textup{(iii)} follow from the definitions.
Define the unitary rotations
$(U_{i,\omega}u)(z)=u(\omega z)$ and
$U_\omega=U_{1,\omega}\oplus U_{2,\omega}$.
Direct computation gives
\begin{equation}\label{eq:threshold-rotated-extension}
U_\omega T_hU_\omega^{-1}
=\overline\omega\,T_{h_\omega},
\qquad h_\omega(z)=\omega^{-1}h(\omega z).
\end{equation}
Rotations preserve the cross-space multiplier class.
Under \textup{(iii)}, $T_{h_\omega}\sim T_h$.
Lemma~\ref{lem:threshold-similarity} gives invertible multipliers
$a,b$ with $ah_\omega-bh\in H^\infty$.
Since $a^{-1},b\in H^\infty$, this implies
\eqref{eq:threshold-rotation-bound}, with a constant depending on
$\omega$.
Lemma~\ref{lem:threshold-rotation} proves \textup{(iv)}.

If \textup{(iv)} holds, Lemma~\ref{lem:threshold-commutator}
provides the bounded map $Ru=hu'$ and
$A_1R^*-R^*A_2=M_h^*$.
Consequently,
\begin{equation}\label{eq:threshold-splitting}
T_h=
\begin{pmatrix}I&-R^*\\0&I\end{pmatrix}
\begin{pmatrix}A_1&0\\0&A_2\end{pmatrix}
\begin{pmatrix}I&R^*\\0&I\end{pmatrix}.
\end{equation}
This proves \textup{(v)}.
Lemma~\ref{lem:threshold-diagonal} and permanence under direct
sums and similarity give \textup{(v)}$\Rightarrow$\textup{(i)}.

Finally, suppose $h\notin H^\infty$ and let $P=(P_{ij})$ be an
idempotent commuting with $T_h$.
The absence of reverse intertwiners proved in
Lemma~\ref{lem:threshold-similarity} gives $P_{21}=0$.
The diagonal blocks commute with $A_1,A_2$ and are idempotent.
Their adjoints are multiplication operators by analytic
idempotent functions, so each is either $0$ or $I$.
If the two diagonal blocks agree, $P^2=P$ forces $P_{12}=0$.
If they differ, the commutation equation gives a bounded
$X:\mathcal{H}_2\to\mathcal{H}_1$ satisfying
$A_1X-XA_2=M_h^*$ or its negative.
Taking adjoints and applying
Lemma~\ref{lem:threshold-commutator} would give $h\in H^\infty$,
a contradiction. Thus $P=0$ or $I$.
When $h\in H^\infty$, \eqref{eq:threshold-splitting} transports
the nontrivial diagonal idempotent to the commutant of $T_h$,
so $T_h$ is strongly reducible.
This proves \textup{(iv)}$\Leftrightarrow$\textup{(vi)} and
the final assertion.
\end{proof}

\begin{corollary}\label{cor:threshold-exclusion}
For every $\tau\geq0$, the strongly irreducible members of the
family \eqref{eq:threshold-operator} fail the Douglas property
and are not weakly homogeneous.
In particular, for every $\tau\geq0$ and $0<\gamma<1/2$,
the symbol $h(z)=(1-z)^{-\gamma}$ gives such an operator.
\end{corollary}

\begin{proof}
The first assertion follows from
Theorem~\ref{thm:threshold-classification}.
The displayed function is unbounded and belongs to $H^2$:
its Taylor coefficients are comparable to $(k+1)^{\gamma-1}$.
The inclusion $H^2\subseteq
\operatorname{Mult}(\mathcal{H}_{1,\tau},\mathcal{H}_{2,\tau})$
proved above makes it an admissible symbol for every $\tau$.
\end{proof}

\begin{proposition}\label{prop:flag-parameter-separation}
Let $\tau,\sigma\geq0$, and let $h,g$ be nonzero admissible
symbols for the corresponding spaces.
If $T_{\tau,h}\sim T_{\sigma,g}$, then $\tau=\sigma$.
\end{proposition}

\begin{proof}
The triangular-intertwiner theorem for $FB_2(\mathbb{D})$
implies $A_{1,\tau}\sim A_{1,\sigma}$; see
\cite[Proposition~3.2 and Corollary~3.3]{Ghara2020}.
Taking adjoints gives a bounded invertible operator
$V:\mathcal{H}_{1,\tau}\to\mathcal{H}_{1,\sigma}$ intertwining
multiplication by $z$.
Polynomial density shows that $V=M_v$ and $V^{-1}=M_u$ for
analytic functions satisfying $uv=1$.
In particular, $v(0)\ne0$, and the constant Taylor coefficient gives
\[
|v(0)|(k+1)^{1-\sigma/2}
\leq\|Vz^k\|_{1,\sigma}
\leq\|V\|(k+1)^{1-\tau/2}.
\]
The corresponding estimate for $V^{-1}$ shows that
$(k+1)^{(\tau-\sigma)/2}$ is bounded above and below.
Hence $\tau=\sigma$.
\end{proof}

Thus varying the spaces produces distinct similarity classes,
even though, for each fixed $\tau$, all bounded nonzero symbols
give the same strongly reducible similarity class, represented by
$A_{1,\tau}\oplus A_{2,\tau}$.
The individual diagonal shifts are already covered by
\cite[Corollary~3.10]{Ghara2020}; the point here is their uniform
extension classification, not a new assertion of weak homogeneity
for those rank-one shifts.

\subsection{Homogeneity and comparison with Ghara's flag models}
\label{subsec:ghara-comparison}

Recall that $Q$ is homogeneous if $\varphi(Q)$ is unitarily
equivalent to $Q$ for every disk automorphism $\varphi$.
An operator $Q$ with spectrum in $\overline{\mathbb{D}}$ is
\emph{M\"obius bounded} if
$\sup_{\varphi\in\operatorname{Aut}(\mathbb{D})}\|\varphi(Q)\|<\infty$.
Similarity to a homogeneous operator implies M\"obius boundedness.

\begin{proposition}\label{prop:flag-homogeneous-similarity}
For the nonzero admissible symbols above,
$T_{\tau,h}$ is similar to a homogeneous operator if and only if
$\tau>1$ and $h\in H^\infty(\mathbb{D})$.
\end{proposition}

\begin{proof}
Similarity to a homogeneous operator implies weak homogeneity,
so Theorem~\ref{thm:threshold-classification} first gives
$h\in H^\infty$.
The first diagonal space has kernel
$\sum_{k\geq0}(k+1)^{\tau-2}(z\overline w)^k$.
By \cite[Corollary~4.5]{Ghara2020}, its operator of multiplication by $z$,
and hence its adjoint, is not M\"obius bounded when $\tau\leq1$.
The first diagonal block of $\varphi(T_{\tau,h})$ is
$\varphi(A_{1,\tau})$, so the whole operator is not M\"obius
bounded in that range either.

If $\tau>1$, the equivalent norms used in
Lemma~\ref{lem:threshold-commutator} identify the two diagonal
shifts, up to similarity, with the homogeneous rank-one operators
on $\mathcal{H}^{(\tau-1)}$ and $\mathcal{H}^{(\tau+1)}$.
For bounded $h$, Theorem~\ref{thm:threshold-classification}
gives $T_{\tau,h}\sim A_{1,\tau}\oplus A_{2,\tau}$.
The direct sum of those homogeneous operators is homogeneous,
proving sufficiency.
\end{proof}

In particular, multiplication by $z$ on the original
Hardy--Sobolev space $\mathcal{H}_{1,0}$ is weakly homogeneous
but is not similar to any homogeneous operator.
This also follows directly, without using the classification of
homogeneous rank-one operators.
For $\varphi_a(z)=(z-a)/(1-az)$, $0<a<1$, one has
\[
\|\varphi_a(M_z^{(1,0)})\|^2
\geq\|\varphi_a\|_{1,0}^2
\geq\|\varphi_a'\|_{H^2}^2
=\frac{1+a^2}{1-a^2}\longrightarrow\infty.
\]
Here $\|1\|_{1,0}=1$ and
$\|u'\|_{H^2}\leq\|u\|_{1,0}$.
Its weak homogeneity already follows from
Lemma~\ref{lem:threshold-diagonal} and is also contained in
\cite[Corollary~3.10]{Ghara2020}.

For a precise comparison, Ghara's standard flag models have
diagonal spaces $\mathcal{H}^{(\lambda)}$ and
$\mathcal{H}^{(\mu)}$, whose kernels are
$(1-z\overline w)^{-\lambda}$ and
$(1-z\overline w)^{-\mu}$.
For $1\leq\lambda\leq\mu<\lambda+2$ and
$0\ne\psi\in C(\overline{\mathbb{D}})\cap
\operatorname{Hol}(\mathbb{D})$,
\cite[Theorem~3.16]{Ghara2020} proves that the corresponding
flag operator is weakly homogeneous exactly when $\psi$ is
nonvanishing on $\overline{\mathbb{D}}$.

There are two distinct relations with our family.
When $0\leq\tau\leq1$, the first diagonal operator is not similar
to a homogeneous operator. Consequently $T_{\tau,h}$ cannot be
similar to a standard flag model with homogeneous diagonal entries:
the triangular-intertwiner theorem
\cite[Corollary~3.3]{Ghara2020} would force similarity of the first
diagonal entries.
This assertion concerns those standard flag models, not every
operator obtained by the jet constructions in that paper.

When $\tau>1$, the coefficient norms in
\eqref{eq:threshold-spaces} are equivalent to those of the standard
pair with
\[
\lambda=\tau-1,\qquad \mu=\tau+1,\qquad \mu-\lambda=2.
\]
These identity maps also intertwine the multiplication operators
defined by the same admissible symbol.
They give a diagonal similarity between the adjoints
of the two block models, hence a similarity between the flag
operators themselves.
Theorem~\ref{thm:threshold-classification} therefore classifies
this derivative-scale endpoint for every $\lambda>0$ and every
admissible cross-space symbol.
For $\tau\geq2$ it is the endpoint of the strict-gap range in
Ghara's Theorem~3.16; for $1<\tau<2$ it also allows
$0<\lambda<1$.
It is not a theorem containing Ghara's strict-gap result as a
special case.

The distinction is visible even for $h(z)=z$.
Our model is weakly homogeneous and strongly reducible for every
$\tau$, since $z\in H^\infty$, whereas Ghara's strict-gap models
with this symbol are not weakly homogeneous because the symbol
has a zero.
The methods share the differential commutator form and the
triangular-intertwiner framework.
Here the commutator has a bounded solution exactly for bounded
symbols, and Lemma~\ref{lem:threshold-rotation} uses compactness
of the rotation group and the Baire category theorem to obtain
boundedness without any boundary-continuity assumption.
These are the additional steps behind the simultaneous
classification of strong reducibility, weak homogeneity,
and the Douglas property in our family.

\section{The Douglas property in arbitrary finite rank}
\label{sec:higher-rank}

The incompatibility in the flag families of
Section~\ref{sec:flag-analysis} motivates a construction without
the flag intertwining assumptions.
We construct operators with the Douglas property in
\(B_r(\mathbb{D})\) for every \(r\geq2\).
The main result, Theorem~\ref{thm:different-weights-douglas},
treats weighted triangular extensions with different diagonal
weights. Range filtrations and bounded coefficient commutators
provide the required Blaschke similarities.
The resulting matrix criteria determine similarity and strong
irreducibility. For Jordan extensions, they also characterize
the strongly reducible cases that are similar to the direct sum
of their original rank-one diagonal blocks.
Logarithmic families give strongly irreducible examples in every
rank under consideration, followed by comparisons with
Hardy-space models.
Throughout this section, \(N_r\) denotes the nilpotent Jordan
block with ones immediately below the diagonal.

\subsection{Range filtrations and coefficient commutators}
\label{subsec:range-filtrations-commutators}

The range filtration provides finite-dimensional quotients on which
intertwining and idempotent equations can be computed explicitly.

\begin{lemma}\label{lem:range-filtration}
Let \(R\in B_q(\mathbb{D})\) act on \(\mathcal{H}\), where
\(q\geq1\), and put
\[
 G_k=\operatorname{Ran}(R^*)^k,\qquad
 E_k=G_k\ominus G_{k+1}\qquad(k\geq0).
\]
Then \(G_k\) is closed and has codimension \(qk\),
\(\dim E_k=q\), and
\begin{equation}\label{eq:range-filtration}
 \mathcal{H}=\bigoplus_{k\geq0}E_k,\qquad
 G_k=\bigoplus_{j\geq k}E_j.
\end{equation}
The map induced by \(R^*\) from \(G_k/G_{k+1}\) to
\(G_{k+1}/G_{k+2}\) is an isomorphism.
When \(q=1\), there are unit vectors \(e_k\in E_k\) and
positive numbers \(v_k\) such that
\begin{equation}\label{eq:leading-coefficient}
 R^*e_k-v_ke_{k+1}\in G_{k+2}.
\end{equation}
\end{lemma}

\begin{proof}
Since \(R\) is surjective, \(R^*\) is bounded below, and every
power of \(R^*\) has closed range.
The restriction \(R:\ker R^{k+1}\to\ker R^k\) is surjective
and has kernel \(\ker R\), of dimension \(q\).
Induction gives \(\dim\ker R^k=qk\).
As \(G_k=(\ker R^k)^\perp\), the codimension and dimension
assertions follow.

Choose a local holomorphic frame
\(\gamma_s(w)=\sum_{j\geq0}w^j\gamma_{s,j}\),
\(1\leq s\leq q\), for the eigenspaces of \(R\) near zero.
The eigenvalue identities imply
\(R\gamma_{s,0}=0\) and
\(R\gamma_{s,j}=\gamma_{s,j-1}\) for \(j\geq1\).
Thus \(\gamma_{s,j}\in\ker R^{j+1}\).
A vector in \(\bigcap_kG_k\) is consequently orthogonal to
every eigenspace near zero. Analytic continuation through local
frames on the connected disk makes it orthogonal to every
eigenspace. The Cowen--Douglas spanning condition forces that
vector to vanish. The orthogonal decompositions in
\eqref{eq:range-filtration} follow.

Finally, \(R^*G_k=G_{k+1}\) and
\(R^*G_{k+1}=G_{k+2}\).
If \(x\in G_k\) and \(R^*x\in G_{k+2}\), injectivity of
\(R^*\) implies \(x\in G_{k+1}\).
The induced quotient map is therefore an isomorphism.
For \(q=1\), its coefficient in unit bases is nonzero;
successive choices of phases make these coefficients positive.
\end{proof}

For rank-one operators \(T_i\in B_1(\mathbb{D})\) on
\(\mathcal{H}_i\), \(1\leq i\leq r\), use the notation
\(G_{i,k},E_{i,k},e_{i,k},v_{i,k}\) of the lemma and set
\[
 p_i(0)=1,\qquad p_i(k)=\prod_{h=0}^{k-1}v_{i,h}
 \quad(k\geq1).
\]
Inner products are linear in the first variable.

\begin{lemma}\label{lem:intertwiner-quotients}
If a bounded operator \(W_{ij}:\mathcal{H}_j\to\mathcal{H}_i\)
satisfies
\begin{equation}\label{eq:normalized-intertwiner}
 W_{ij}T_j^*=T_i^*W_{ij},\qquad
 \langle W_{ij}e_{j,0},e_{i,0}\rangle=1,
\end{equation}
then, for every \(k\geq0\),
\[
 W_{ij}G_{j,k}\subseteq G_{i,k},\qquad
 W_{ij}e_{j,k}-\frac{p_i(k)}{p_j(k)}e_{i,k}\in G_{i,k+1},
 \qquad 0<\frac{p_i(k)}{p_j(k)}\leq\|W_{ij}\|.
\]
\end{lemma}

\begin{proof}
The range inclusion follows from
\(W_{ij}(T_j^*)^k=(T_i^*)^kW_{ij}\).
Write \(W_{ij}e_{j,k}=t_ke_{i,k}+g_k\), where
\(g_k\in G_{i,k+1}\). Comparing the coefficients in
\(E_{i,k+1}\) in the intertwining equation gives
\(v_{j,k}t_{k+1}=v_{i,k}t_k\).
As \(t_0=1\), induction yields \(t_k=p_i(k)/p_j(k)\).
The coefficient of a unit vector has modulus at most
\(\|W_{ij}\|\), giving the last assertion.
\end{proof}

\begin{lemma}\label{lem:negative-scale}
For the decomposition in Lemma~\ref{lem:range-filtration}, let
\(D\) be the positive diagonal operator acting as \((k+1)I\)
on \(E_k\), with its maximal domain. Then
\[
 \|D^{-1}R^*x\|\leq\|R\|\,\|D^{-1}x\|
 \qquad(x\in\mathcal{H}).
\]
\end{lemma}

\begin{proof}
Let \(\Pi_n\) project onto \(\bigoplus_{k=0}^n E_k\).
Invariance of \(G_{n+1}\) gives
\(\Pi_nR^*=\Pi_nR^*\Pi_n\).
For \(b_k=(k+1)^{-2}\), summation of nonnegative terms yields
\[
 \|D^{-1}y\|^2
 =\sum_{n\geq0}(b_n-b_{n+1})\|\Pi_ny\|^2.
\]
Apply this identity to \(y=R^*x\), using
\(\|\Pi_nR^*x\|\leq\|R\|\|\Pi_nx\|\).
\end{proof}

We next give a sufficient condition for bounded coefficient
commutators of every finite order. Let \((e_k)_{k\geq0}\) be an
orthonormal basis of \(\mathcal{H}\), and define
\[
 De_k=(k+1)e_k,\qquad
 \operatorname{Dom}D=
 \left\{\sum_{k\geq0}x_ke_k:
       \sum_{k\geq0}(k+1)^2|x_k|^2<\infty\right\}.
\]
For a complex sequence \(\ell=(\ell_k)_{k\geq0}\), let \(L\)
denote the closed diagonal operator with maximal domain
\begin{equation}\label{eq:diagonal-L}
 Le_k=\ell_ke_k,\qquad
 \operatorname{Dom}L=
 \left\{\sum_{k\geq0}x_ke_k:
       \sum_{k\geq0}|\ell_k|^2|x_k|^2<\infty\right\}.
\end{equation}
For a bounded operator \(Q:\mathcal{H}^{\oplus d}\to\mathcal{H}\),
write \(Q^{[m]}\) for the coefficient prescription
\[
 \langle Q^{[m]}e_h^{(a)},e_k\rangle
 = (\ell_k-\ell_h)^m\langle Qe_h^{(a)},e_k\rangle,
 \qquad 1\leq a\leq d,
\]
when it defines a bounded operator; here \(e_h^{(a)}\) is
\(e_h\) in the \(a\)-th summand, and \(Q^{[0]}=Q\).
The scale estimates below use the following bounded oscillation
condition:
\begin{equation}\label{eq:dyadic-oscillation}
 \ell_0=0,\qquad
 M_\ell=
 \sup_{\substack{k,j\geq0\\k\leq j\leq2k+1}}
 |\ell_j-\ell_k|<\infty.
\end{equation}

\begin{lemma}\label{lem:higher-commutators}\label{lem:dyadic-commutator}
Assume \eqref{eq:dyadic-oscillation}. Let
\(Q:\mathcal{H}^{\oplus d}\to\mathcal{H}\) be bounded, with
\(Q\operatorname{Dom}(D^{\oplus d})\subseteq\operatorname{Dom}D\),
and suppose that
\begin{equation}\label{eq:two-scale-bounds}
 \begin{aligned}
 \|DQF\|&\leq c_+\|D^{\oplus d}F\|,
     &&F\in\operatorname{Dom}(D^{\oplus d}),\\
 \|D^{-1}QF\|&\leq c_-\|(D^{-1})^{\oplus d}F\|,
     &&F\in\mathcal{H}^{\oplus d}.
 \end{aligned}
\end{equation}
Then \(Q^{[m]}\) is bounded for every integer \(m\geq1\).
Moreover,
\[
 Q\operatorname{Dom}(L^{\oplus d})\subseteq\operatorname{Dom}L,
 \qquad LQF-QL^{\oplus d}F=Q^{[1]}F
 \quad(F\in\operatorname{Dom}(L^{\oplus d})),
\]
and
\begin{equation}\label{eq:first-commutator-bound}
 \|Q^{[1]}\|
 \leq\bigl(8\max\{c_+,c_-\}+2\|Q\|\bigr)M_\ell.
\end{equation}
The domain inclusion and commutator identity remain valid for an
arbitrary complex sequence \(\ell\) whenever \(Q^{[1]}\) is
bounded, without the scale hypotheses.
\end{lemma}

\begin{proof}
Let \(P_u\) project onto the coordinates
\(2^u\leq k+1<2^{u+1}\), and put \(a_u=\ell_{2^u-1}\).
On \(\operatorname{Ran}P_u\), write the diagonal matrix with
entries \(\ell_k\) as \(a_uI+R_u\). Then
\[
 \|R_u\|\leq M_\ell,\qquad
 |a_u-a_v|\leq M_\ell|u-v|.
\]
In particular,
\(|\ell_k|\leq M_\ell(1+\log_2(k+1))\), and hence
\(\operatorname{Dom}D\subseteq\operatorname{Dom}L\).

Write \(c=\max\{c_+,c_-\}\).
When \(u\geq v\), the positive-scale estimate in
\eqref{eq:two-scale-bounds} gives
\(\|P_uQP_v^{\oplus d}\|\leq2c\,2^{v-u}\).
When \(u<v\), the negative-scale estimate gives
\(\|P_uQP_v^{\oplus d}\|\leq2c\,2^{u-v}\).
Thus
\begin{equation}\label{eq:dyadic-block-bound}
 \|P_uQP_v^{\oplus d}\|\leq2c\,2^{-|u-v|}.
\end{equation}
On a block \(V:\operatorname{Ran}P_v^{\oplus d}
\to\operatorname{Ran}P_u\), the map
\[
 V\longmapsto(a_u-a_v)V+R_uV-VR_v^{\oplus d}
\]
has norm at most \(M_\ell(|u-v|+2)\).
Its \(m\)-th power multiplies each matrix coefficient by
\((\ell_k-\ell_h)^m\). Consequently,
\[
 \|P_uQ^{[m]}P_v^{\oplus d}\|
 \leq2cM_\ell^m(|u-v|+2)^m2^{-|u-v|}.
\]
The scalar majorant has uniformly bounded row and column sums,
because \(\sum_{n\in\mathbb{Z}}(|n|+2)^m2^{-|n|}<\infty\).
The block Schur estimate gives the bounded operator \(Q^{[m]}\)
with the prescribed coefficients.

For the sharper first-order bound, let \(L^{(0)}\) be the maximal
diagonal operator taking the value \(a_u\) on
\(\operatorname{Ran}P_u\). The operator \(L-L^{(0)}\) is
bounded with norm at most \(M_\ell\), and the two diagonal
operators have the same domain.
By \eqref{eq:dyadic-block-bound}, the blocks of the coefficient
commutator with \(L^{(0)}\) have norm at most
\(2cM_\ell|u-v|2^{-|u-v|}\).
Their row and column sums are at most \(8cM_\ell\), since
\(\sum_{n\in\mathbb{Z}}|n|2^{-|n|}=4\).
The commutator with the bounded difference \(L-L^{(0)}\) has
norm at most \(2M_\ell\|Q\|\).
Adding the two estimates proves
\eqref{eq:first-commutator-bound}.

For the domain assertion, only boundedness of \(Q^{[1]}\) is
needed. If \(F\) has finite coordinate support, the coefficients
of \(QL^{\oplus d}F+Q^{[1]}F\) are those of \(QF\) multiplied
by \(\ell_k\). Since this vector belongs to \(\mathcal{H}\),
the maximal-domain definition gives
\(QF\in\operatorname{Dom}L\) and
\(LQF=QL^{\oplus d}F+Q^{[1]}F\).
For a general \(F\in\operatorname{Dom}(L^{\oplus d})\),
take finite coordinate truncations converging in the graph norm
of \(L^{\oplus d}\). Boundedness of \(Q\) and \(Q^{[1]}\),
followed by closedness of \(L\), gives the asserted domain
invariance and identity.
\end{proof}

\subsection{Compatible extensions}
\label{subsec:abstract-higher-commutator}

The abstract construction uses compatible rank-one diagonal
operators and their Blaschke decomposition maps.

Fix \(r\geq2\) and \(T_i\in B_1(\mathbb{D})\) on
\(\mathcal{H}_i\), with
\(\sigma(T_i)=\overline{\mathbb{D}}\).
Retain the range-filtration notation and the products \(p_i(k)\)
introduced above. Let \(\ell\) be any complex sequence with
\(\ell_0=0\). The coefficient notation \(Q^{[m]}\) is used
between these component bases and their finite direct sums.
No dyadic condition on \(\ell\) is imposed in the following
abstract construction: boundedness of the required coefficient
commutators is assumed directly. The diagonal operators need not
be weighted shifts.

Suppose that bounded operators
\(W_{ij}:\mathcal{H}_j\to\mathcal{H}_i\), \(i\geq j\), satisfy
\begin{equation}\label{eq:abstract-coherent-intertwiners}
 W_{ii}=I,\qquad W_{ij}T_j^*=T_i^*W_{ij},\qquad
 W_{ih}W_{hj}=W_{ij}\quad(i\geq h\geq j),
\end{equation}
and \(\langle W_{ij}e_{j,0},e_{i,0}\rangle=1\).
Assume that \(W_{ij}^{[1]}=0\) for \(i>j\geq2\), and that
\((T_i^*)^{[m]}\) is bounded for \(2\leq i\leq r\),
\(1\leq m<i\).
For every nonconstant finite Blaschke product \(B\) of degree \(d\),
suppose that bounded isomorphisms
\(J_{i,B}:\mathcal{H}_i^{\oplus d}\to\mathcal{H}_i\) satisfy
\begin{equation}\label{eq:abstract-compatible-decompositions}
 B(T_i^*)J_{i,B}=J_{i,B}(T_i^*)^{\oplus d},\qquad
 W_{ij}J_{j,B}=J_{i,B}W_{ij}^{\oplus d},
\end{equation}
and that \(J_{i,B}^{[m]}\) is bounded for
\(2\leq i\leq r\), \(1\leq m<i\).

For a strictly lower triangular matrix \(N\in M_r(\mathbb{C})\),
define a lower triangular bounded operator \(A\) by
\begin{equation}\label{eq:abstract-higher-model}
 A_{ii}=T_i^*,\qquad
 A_{ij}=\sum_{m=1}^{i-j}\frac{(N^m)_{ij}}{m!}
              (T_i^*)^{[m]}W_{ij}\quad(i>j).
\end{equation}

\begin{theorem}\label{thm:abstract-higher-commutator}
Under the preceding assumptions, \(A^*\in B_r(\mathbb{D})\),
\(\sigma(A^*)=\overline{\mathbb{D}}\), and \(A^*\) has the
Douglas property. If \(N=N_r\) and
\begin{equation}\label{eq:abstract-adjacent-growth}
 \sup_{k\geq0}\frac{p_{i+1}(k)}{p_i(k)}|\ell_k|=\infty
 \qquad(1\leq i<r),
\end{equation}
then \(A^*\) is strongly irreducible.
\end{theorem}
\begin{proof}
The Cowen--Douglas and spectral assertions follow immediately from
Lemma~\ref{lem:triangular-CD}; in particular, the spectral radius
of \(A\) is one.
The bounded coefficient commutators obey the Leibniz rule
\begin{equation}\label{eq:coefficient-Leibniz}
 (QR)^{[m]}=\sum_{a=0}^m\binom ma Q^{[a]}R^{[m-a]}
\end{equation}
whenever the operators on the right are bounded.
Indeed, apply the binomial identity
\(\ell_k-\ell_h=(\ell_k-\ell_j)+(\ell_j-\ell_h)\)
in each matrix coefficient. Every resulting series is absolutely
convergent by Cauchy--Schwarz, since it is the product of a row of
\(Q^{[a]}\) and a column of \(R^{[m-a]}\).
The same argument applies to rectangular operators and direct sums.

Repeated use of \eqref{eq:coefficient-Leibniz} gives, for
\(i\geq2\), \(m<i\), and \(\rho>1\),
\[
 \|((T_i^*)^n)^{[m]}\|
 \leq C_{m,\rho}(1+n)^m\rho^n.
\]
In fact, distribute the \(m\) coefficient commutators among the
\(n\) factors. At most \(m\) factors have positive commutator
order; the intervening factors form at most \(m+1\) powers of
\(T_i^*\), controlled by the spectral-radius estimate.
Taylor coefficients therefore show that
\((f(T_i^*))^{[m]}\) is bounded whenever \(f\) is holomorphic on
a neighborhood of \(\overline{\mathbb{D}}\).

Define \(\Phi(f)\) by replacing \((T_i^*)^{[m]}\) in the
formula for \(A\) by \((f(T_i^*))^{[m]}\), and replacing the
diagonal entry by \(f(T_i^*)\).
The coherence of \(W_{ij}\), the identities
\(W_{ij}^{[m]}=0\) for \(i>j\geq2\) and \(m\geq1\), and
\eqref{eq:coefficient-Leibniz} give
\[
 \Phi(fg)=\Phi(f)\Phi(g),\qquad \Phi(1)=I,\qquad \Phi(z)=A.
\]
To check the first identity, terms passing through component \(h\)
and having orders \(a,b\) have coefficient
\((N^a)_{ih}(N^b)_{hj}/(a!b!)\).
Summation over \(h\) yields \((N^{a+b})_{ij}/(a!b!)\), and
summation over \(a+b=m\) gives the Leibniz rule.
If \(h=1\), the second order is necessarily zero, so no
coefficient-commutation assumption on \(W_{i1}\) is used.
The norm-convergent Taylor calculus now gives \(\Phi(f)=f(A)\).

For a fixed \(B\), form the lower triangular operator \(X_B\)
with diagonal blocks \(J_{i,B}\) and lower blocks
\[
 (X_B)_{ij}=\sum_{m=1}^{i-j}\frac{(N^m)_{ij}}{m!}
               J_{i,B}^{[m]}W_{ij}^{\oplus d}\quad(i>j).
\]
It is bounded and invertible. Apply the same Leibniz computation
to \(B(T_i^*)J_{i,B}=J_{i,B}(T_i^*)^{\oplus d}\).
The compatibility of the \(J_{i,B}\) and \(W_{ij}\) gives
\(B(A)X_B=X_BA^{\oplus d}\), after permuting the summands.
Application to \(B^\#\), followed by taking adjoints, proves the
Douglas property.

For strong irreducibility, put
\(\mathcal{G}_k=\bigoplus_iG_{i,k}\).
Every coefficient commutator \((T_i^*)^{[m]}\) sends
\(G_{i,k}\) into \(G_{i,k+1}\), because its coefficient
support is contained in that of \(T_i^*\).
Lemma~\ref{lem:intertwiner-quotients} therefore gives
\(A\mathcal{G}_k\subseteq\mathcal{G}_{k+1}\).
For \(y\in\mathcal{G}_{k+1}\), solve \(Ax=y\) successively
by components. At step \(i\), the right-hand side
\(y_i-\sum_{j<i}A_{ij}x_j\) lies in \(G_{i,k+1}\), and
\(T_i^*:G_{i,k}\to G_{i,k+1}\) is bijective.
Thus \(A\mathcal{G}_k=\mathcal{G}_{k+1}\) and
\(\operatorname{Ran}A^k=\mathcal{G}_k\).

The leading coefficient of
\((T_i^*)^{[m]}W_{ij}\) from degree \(k\) to degree \(k+1\)
is
\[
 \frac{p_i(k)}{p_j(k)}v_{i,k}
       (\ell_{k+1}-\ell_k)^m.
\]
Consequently, if \(D_k=\operatorname{diag}(p_1(k),\ldots,p_r(k))\),
the matrix induced by \(A\) on consecutive range quotients is
\(D_{k+1}\exp((\ell_{k+1}-\ell_k)N)D_k^{-1}\).
Telescoping gives the cumulative matrices
\[
 \mathcal{P}_k=D_k\exp(\ell_kN),\qquad \mathcal{P}_0=I_r.
\]
A bounded idempotent \(Q\) commuting with \(A\) preserves every
\(\mathcal{G}_k\). Its induced quotient matrices satisfy
\(F_k=\mathcal{P}_kF_0\mathcal{P}_k^{-1}\),
\(F_k^2=F_k\), and \(\|F_k\|\leq\|Q\|\).
For \(i<j\), the ratio \(p_i(k)/p_j(k)\) is bounded below,
because \(p_j(k)/p_i(k)\leq\|W_{ji}\|\).
Condition \eqref{eq:abstract-adjacent-growth} implies that
\((\ell_k)\) is unbounded.
Thus the polynomial entries on and above the diagonal of
\(\exp(zN)F_0\exp(-zN)\) must be constant.
Their derivatives at zero show that \([N,F_0]_{ij}=0\) for
\(i\leq j\). For the lower Jordan block,
\([N,F_0]_{ij}=(F_0)_{i-1,j}-(F_0)_{i,j+1}\), with boundary
terms zero. Starting with \(i=1\) and proceeding down the rows
shows that \(F_0\) is lower triangular.
Its first subdiagonal after conjugation is
\[
 (F_0)_{i+1,i}+\ell_k\bigl((F_0)_{ii}-(F_0)_{i+1,i+1}\bigr).
\]
Uniform boundedness after multiplication by
\(p_{i+1}(k)/p_i(k)\), together with
\eqref{eq:abstract-adjacent-growth}, forces all diagonal entries
of \(F_0\) to coincide.
A triangular idempotent with constant diagonal is either zero or
the identity. Hence all quotient matrices have that same value.
Relative to
\(\bigoplus_{k\geq0}(\bigoplus_iE_{i,k})\), the operator \(Q\)
is lower triangular. If all its diagonal blocks vanish, the
identities
\[
 Q_{k,j}=\sum_{u=j}^kQ_{k,u}Q_{u,j}\qquad(k\geq j)
\]
give \(Q_{k,j}=0\) by induction on \(k-j\).
If all diagonal blocks are \(I_r\), apply the same argument
to \(I-Q\). Thus \(Q=0\) or \(I\), proving strong
irreducibility.
\end{proof}

\begin{corollary}\label{cor:bounded-shears}
Let \(A\) be as in Theorem~\ref{thm:abstract-higher-commutator},
and let \(Z\) be any bounded strictly lower triangular block
operator on \(\bigoplus_i\mathcal{H}_i\).
Then \(((I+Z)A(I+Z)^{-1})^*\) has the Douglas property
and is strongly irreducible whenever \(A^*\) is.
\end{corollary}
\begin{proof}
Since \(Z^r=0\), the inverse of \(I+Z\) is the finite sum
\(\sum_{m=0}^{r-1}(-Z)^m\).
The assertions follow from similarity invariance
(Lemma~\ref{lem:permanence}).
\end{proof}

\begin{corollary}\label{cor:scale-criterion}
For the rank-one operators and bases above and \(2\leq i\leq r\), set
\(D_ie_{i,k}=(k+1)e_{i,k}\) and let \(L_i\) be the maximal
diagonal operator with entries \(\ell_k\).
Assume \eqref{eq:dyadic-oscillation}.
For \(2\leq i\leq r\), suppose that
\[
 T_i^*\operatorname{Dom}D_i\subseteq\operatorname{Dom}D_i,
 \qquad \|D_iT_i^*x\|\leq c_i\|D_ix\|
 \quad(x\in\operatorname{Dom}D_i).
\]
For every nonconstant finite Blaschke product \(B\) of degree \(d\),
let \(J_{i,B}:\mathcal{H}_i^{\oplus d}\to\mathcal{H}_i\)
be bounded isomorphisms. For \(2\leq i\leq r\), assume
\(J_{i,B}\operatorname{Dom}(D_i^{\oplus d})
\subseteq\operatorname{Dom}D_i\) and
\[
 \begin{aligned}
 \|D_iJ_{i,B}F\|&\leq c_{i,B}\|D_i^{\oplus d}F\|,
       &&F\in\operatorname{Dom}(D_i^{\oplus d}),\\
 \|D_i^{-1}J_{i,B}F\|&\leq c_{i,B}
       \|(D_i^{-1})^{\oplus d}F\|,
       &&F\in\mathcal{H}_i^{\oplus d}.
 \end{aligned}
\]
Then \((T_i^*)^{[m]}\) and \(J_{i,B}^{[m]}\) are bounded
for every \(i\geq2\) and every finite \(m\geq1\).
In addition, \(T_i^*\) and \(J_{i,B}\) preserve the corresponding
domains of \(L_i\), and their first coefficient commutators are
the bounded extensions of the actual commutators with \(L_i\).
Thus the coefficient-commutator hypotheses of
Theorem~\ref{thm:abstract-higher-commutator} hold whenever its
algebraic intertwining and compatibility assumptions are satisfied.
\end{corollary}

\begin{proof}
Lemma~\ref{lem:negative-scale} gives the negative-scale estimate
for each \(T_i^*\). Apply
Lemma~\ref{lem:higher-commutators} first to \(Q=T_i^*\), with
\(d=1\), and then to \(Q=J_{i,B}\).
\end{proof}

\begin{remark}
The constants may depend on \(i\) and \(B\).
No scale estimate for \(J_{i,B}^{-1}\) is required.
\end{remark}

\subsection{Weighted extensions and the Douglas property}
\label{subsec:different-weights}

The following concrete construction allows different scalar weights
on all diagonal components. It requires a bounded inclusion only
when the corresponding entry of the coupling matrix is nonzero.
The hypotheses concern adjacent weight ratios, rather than merely
polynomial bounds on the individual weights.

Let \(r\geq2\), let \(\beta_i(k)>0\), \(\beta_i(0)=1\), and assume
\begin{equation}\label{eq:general-rank-weight-regularity}
 \sup_{k\geq0}(k+1)
 \left|\frac{\beta_i(k+1)}{\beta_i(k)}-1\right|<\infty
 \qquad(1\leq i\leq r).
\end{equation}
Let \(N\in M_r(\mathbb{C})\) be strictly lower triangular.
For every pair \(i>j\) with \(N_{ij}\ne0\), assume
\begin{equation}\label{eq:general-rank-inclusions}
 \sup_{k\geq0}\frac{\beta_i(k)}{\beta_j(k)}<\infty.
\end{equation}
Put \(\mathcal{H}_i=\mathcal{H}_{\beta_i}\),
\(e_{i,k}=z^k/\beta_i(k)\), and \(T_i=M_z^*\) on
\(\mathcal{H}_i\). Identify the orthogonal sum
\(\bigoplus_{i=1}^r\mathcal{H}_i\) with the sum of its
\(r\)-dimensional monomial spaces
\(E_k=\operatorname{span}\{e_{1,k},\ldots,e_{r,k}\}\).
For a sequence \(\ell\) satisfying \eqref{eq:dyadic-oscillation}, set
\[
 D_k=\operatorname{diag}(\beta_1(k),\ldots,\beta_r(k)),
 \qquad \mathcal{P}_k=D_k\exp(\ell_kN).
\]
Define \(T\) by making \(T^*:E_k\to E_{k+1}\) the matrix
\begin{equation}\label{eq:general-rank-shift}
 A_k=\mathcal{P}_{k+1}\mathcal{P}_k^{-1}
 =D_{k+1}\exp\bigl((\ell_{k+1}-\ell_k)N\bigr)D_k^{-1}.
\end{equation}
The ordering of the bases of \(E_k\) is the indicated ordering of
the component spaces.

\begin{theorem}\label{thm:different-weights-douglas}
Under \eqref{eq:general-rank-weight-regularity},
\eqref{eq:general-rank-inclusions}, and
\eqref{eq:dyadic-oscillation}, the matrices
\eqref{eq:general-rank-shift} define a bounded operator.
The resulting \(T\) belongs to \(B_r(\mathbb{D})\), has spectrum
\(\overline{\mathbb{D}}\), and has the Douglas property.
Every operator similar to \(T\) has the same properties.
In particular, these operators are weakly homogeneous.
\end{theorem}

\begin{proof}
If \((N^m)_{ij}\ne0\), some product of \(m\) nonzero
entries of \(N\) connects column \(j\) to row \(i\).
Multiplying the corresponding bounds in
\eqref{eq:general-rank-inclusions} shows that
\(\sup_k\beta_i(k)/\beta_j(k)<\infty\).
Thus the natural inclusion \(W_{ij}:\mathcal{H}_j\to\mathcal{H}_i\),
\(W_{ij}f=f\), is bounded for every pair occurring in a nonzero
power of \(N\). We call such pairs active in this proof.
The \((i,j)\)-entry of \(A_k\) is
\[
 \frac{\beta_i(k+1)}{\beta_j(k)}
 \sum_{m=0}^{r-1}
 \frac{(\ell_{k+1}-\ell_k)^m}{m!}(N^m)_{ij}.
\]
The adjacent weight ratios and the increments of \(\ell\) are
bounded. The inclusion assumptions therefore make these entries
uniformly bounded. This proves boundedness of \(T\).
Relative to the component spaces, \(T\) is upper triangular with
diagonal entries \(M_z^*\) on \(\mathcal{H}_i\).
Lemmas~\ref{lem:weighted-rank-one} and \ref{lem:triangular-CD}
give the Cowen--Douglas and spectral assertions.

Fix a nonconstant finite Blaschke product \(B\) of degree \(d\).
Choose a regular value \(b\in\mathbb{D}\) of \(B\), and put
\(\chi_b(z)=(b-z)/(1-\overline b z)\).
Then \(\widetilde B=\chi_b\circ B\) has \(d\) distinct zeros
\(\zeta_1,\ldots,\zeta_d\).
Set \(u_a(z)=(1-\overline{\zeta_a}z)^{-1}\).
The Riesz-basis construction and bounded automorphism composition
operators in \cite[Theorem~2.1 and Lemma~4.2]{HouJiang} show
that
\[
 (f_1,\ldots,f_d)\longmapsto
     \sum_{a=1}^d u_a(f_a\circ\widetilde B)
\]
is a bounded isomorphism on every weighted Hardy space satisfying
\eqref{eq:general-rank-weight-regularity}.
A unimodular factor in \(\widetilde B\) only changes the
unimodular constants in that basis.
Replacing each \(f_a\) by \(f_a\circ\chi_b\) and using
\(\chi_b\circ\chi_b=\operatorname{id}\) gives the common formula
\begin{equation}\label{eq:common-decomposition}
 J_{i,B}(f_1,\ldots,f_d)
 =\sum_{a=1}^d u_a(f_a\circ B),
 \qquad 1\leq i\leq r.
\end{equation}
Each \(J_{i,B}\) is a bounded isomorphism and satisfies
\(B(T_i^*)J_{i,B}=J_{i,B}(T_i^*)^{\oplus d}\).
Their common analytic formula also gives
\(W_{ij}J_{j,B}=J_{i,B}W_{ij}^{\oplus d}\) for every active pair.

For \(\varepsilon\in\{-1,1\}\), the weights
\((k+1)^\varepsilon\beta_i(k)\) still satisfy
\eqref{eq:general-rank-weight-regularity}, since their adjacent
ratios are
\[
 \left(\frac{k+2}{k+1}\right)^\varepsilon
           \frac{\beta_i(k+1)}{\beta_i(k)}.
\]
Hence the same formula for \(J_{i,B}\) is bounded on both
scales. If \(D_ie_{i,k}=(k+1)e_{i,k}\), the positive scale
is \(\operatorname{Dom}D_i\) with norm \(\|D_i\cdot\|\);
the negative scale is the completion in the norm
\(\|D_i^{-1}\cdot\|\).
The two scale estimates and domain inclusion in
Lemma~\ref{lem:higher-commutators} therefore hold, giving bounded
operators \(J_{i,B}^{[m]}\) for every finite \(m\).
Set
\[
 (X_B)_{ii}=J_{i,B},\qquad
 (X_B)_{ij}=
 \sum_{m=1}^{r-1}\frac{(N^m)_{ij}}{m!}
 J_{i,B}^{[m]}W_{ij}^{\oplus d}\quad(i>j),
\]
where a zero summand is omitted, so no inclusion operator is needed
for an inactive pair, and let \((X_B)_{ij}=0\) for \(i<j\).
These formulas define a bounded operator
\(X_B:\bigoplus_{i=1}^r\mathcal{H}_i^{\oplus d}
\to\bigoplus_{i=1}^r\mathcal{H}_i\).
Its finite triangular block matrix has invertible diagonal blocks,
so \(X_B\) is invertible.

For clarity, we check the intertwining relation on monomial
coefficients. Write
\[
 J_{i,B}(0,\ldots,z^h,\ldots,0)
 =\sum_{k\geq0}\eta_{k,h}^{(a)}z^k,
\]
where \(z^h\) occupies channel \(a\).
The coefficients \(\eta_{k,h}^{(a)}\) do not depend on \(i\),
because all the maps have the same analytic formula.
The normalized matrix coefficient of \(J_{i,B}\) is therefore
\(\eta_{k,h}^{(a)}\beta_i(k)/\beta_i(h)\).
It follows directly from the definition of \(X_B\) that its
matrix coefficient from monomial degree \(h\) in channel \(a\)
to degree \(k\) is
\begin{equation}\label{eq:general-rank-X-coefficients}
 (X_B)_{k;(a,h)}
 =\eta_{k,h}^{(a)}\mathcal{P}_k\mathcal{P}_h^{-1}.
\end{equation}

Let \(B(z)=\sum_{m\geq0}b_mz^m\).
Telescoping \eqref{eq:general-rank-shift}, followed by the
norm-convergent Taylor functional calculus, shows that the
coefficient of \(B(T^*)\) from degree \(h\) to degree \(k\) is
\(b_{k-h}\mathcal{P}_k\mathcal{P}_h^{-1}\) for \(k\geq h\),
and is zero otherwise.
Thus the coefficient of \(B(T^*)X_B\) from \((a,h)\) to \(k\) is
\[
 \left(\sum_{j=0}^k b_{k-j}\eta_{j,h}^{(a)}\right)
 \mathcal{P}_k\mathcal{P}_h^{-1}.
\]
The scalar relation \(B(M_z)J_{i,B}=J_{i,B}M_z^{\oplus d}\),
written in unnormalized monomials, gives
\[
 \sum_{j=0}^k b_{k-j}\eta_{j,h}^{(a)}=\eta_{k,h+1}^{(a)}.
\]
On the other hand, the coefficient of \(X_B(T^*)^{\oplus d}\) is
\[
 \eta_{k,h+1}^{(a)}\mathcal{P}_k\mathcal{P}_{h+1}^{-1}A_h
 =\eta_{k,h+1}^{(a)}\mathcal{P}_k\mathcal{P}_h^{-1}.
\]
The coefficient identities involve only finite sums and yield
\(B(T^*)X_B=X_B(T^*)^{\oplus d}\), after the canonical
permutation of summands. Applying the result to \(B^\#\) and
taking adjoints proves the Douglas property for \(T\).
The similarity assertion follows from similarity invariance,
and degree-one Blaschke products give weak homogeneity.
\end{proof}

\begin{remark}
For any rank, bounded strictly lower triangular block operators
\(Z\) give the similar models \((I+Z)T^*(I+Z)^{-1}\), as in
Corollary~\ref{cor:bounded-shears}.
When all weights equal \(\beta\), one has
\(\mathcal{P}_k=\beta(k)\exp(\ell_kN)\).
In this case any nilpotent matrix is allowed up to a constant
change of basis: such a change puts it in strictly lower triangular
form and induces a bounded invertible operator on
\(\mathcal{H}_{\beta}\otimes\mathbb{C}^r\).
\end{remark}

\subsection{Similarity and strong reducibility}
\label{subsec:weighted-classification}

The normalizations give $\mathcal{P}_0=I_r$.
In the orthonormal degree decomposition, the matrices of $T^*$
between consecutive summands are
\[
 A_k=D_{k+1}\exp\bigl((\ell_{k+1}-\ell_k)N\bigr)D_k^{-1}
     =\mathcal{P}_{k+1}\mathcal{P}_k^{-1}.
\]
The bounded increments of $\ell$, the adjacent weight bounds, and
the weight-ratio bounds for active pairs imply
$\sup_k(\|A_k\|+\|A_k^{-1}\|)<\infty$.
For the inverse, use
$A_k^{-1}=D_k\exp(- (\ell_{k+1}-\ell_k)N)D_{k+1}^{-1}$;
the ratios occurring in its nonzero off-diagonal terms are
$\beta_i(k)/\beta_j(k+1)$ with $i>j$.
Consequently,
\[
 \operatorname{Ran}(T^*)^k=\bigoplus_{j\geq k}E_j\qquad(k\geq0).
\]
The consecutive range quotients are therefore the
\(r\)-dimensional degree spaces.

\begin{proposition}\label{prop:different-weights-matrix-criteria}
Let $r\geq1$, and let $T^*$ and $\widetilde T^*$ be block forward shifts on
$\ell^2(\mathbb{N}_0;\mathbb{C}^r)$, with matrix weights
$A_k,\widetilde A_k\in GL_r(\mathbb{C})$, respectively.
Assume that
\[
 \sup_{k\geq0}\bigl(
 \|A_k\|+\|A_k^{-1}\|
 +\|\widetilde A_k\|+\|\widetilde A_k^{-1}\|
 \bigr)<\infty,
\]
and define the cumulative matrices by
\[
 \mathcal{P}_0=\widetilde{\mathcal{P}}_0=I_r,\qquad
 \mathcal{P}_k=A_{k-1}\cdots A_0,\qquad
 \widetilde{\mathcal{P}}_k
 =\widetilde A_{k-1}\cdots\widetilde A_0\quad(k\geq1).
\]
Then $T\sim\widetilde T$ if and only if some
$F\in GL_r(\mathbb{C})$ satisfies
\begin{equation}\label{eq:different-weights-similarity}
 \sup_{k\geq0}\left(
 \|\widetilde{\mathcal{P}}_kF\mathcal{P}_k^{-1}\|
 +\|\mathcal{P}_kF^{-1}\widetilde{\mathcal{P}}_k^{-1}\|
 \right)<\infty.
\end{equation}
Moreover, $T$ is strongly irreducible if and only if the only
matrices $F\in M_r(\mathbb{C})$ satisfying
\begin{equation}\label{eq:different-weights-idempotent-criterion}
 F^2=F,\qquad
 \sup_{k\geq0}\|\mathcal{P}_kF\mathcal{P}_k^{-1}\|<\infty
\end{equation}
are $0$ and $I_r$.
In particular, similarity implies
\begin{equation}\label{eq:matrix-shift-determinant-invariant}
 0<c\leq
 \left|\frac{\det\widetilde{\mathcal{P}}_k}
                  {\det\mathcal{P}_k}\right|
 \leq C<\infty\qquad(k\geq0)
\end{equation}
for some constants $c,C$.
\end{proposition}

\begin{proof}
Let $E_k$ be the copy of $\mathbb{C}^r$ in degree $k$.
Uniform invertibility of the weights gives
\[
 \operatorname{Ran}(T^*)^k=\bigoplus_{j\geq k}E_j,
\]
and the same identity holds for $\widetilde T^*$.
The map induced by $T^*$ from the quotient of its $k$th range
by its $(k+1)$st range to the next such quotient is $A_k$.

If $XT^*=\widetilde T^*X$ with $X$ bounded and invertible,
then $X$ maps each of these ranges onto its counterpart.
Its induced matrices $F_k$ satisfy
\[
 F_{k+1}A_k=\widetilde A_kF_k,\qquad
 \|F_k\|\leq\|X\|,\qquad
 \|F_k^{-1}\|\leq\|X^{-1}\|.
\]
Induction gives
$F_k=\widetilde{\mathcal{P}}_kF_0\mathcal{P}_k^{-1}$,
which proves necessity of
\eqref{eq:different-weights-similarity}.
Conversely, given such a matrix $F$, let
$F_k=\widetilde{\mathcal{P}}_kF\mathcal{P}_k^{-1}$.
The block diagonal operator $X=\bigoplus_{k\geq0}F_k$ is
bounded and invertible, and
$F_{k+1}A_k=\widetilde A_kF_k$ proves
$XT^*=\widetilde T^*X$.
Similarity is invariant under adjoints, so the first assertion
follows.

Suppose that $Q^2=Q$ and $QT^*=T^*Q$.
It preserves every range of $(T^*)^k$ and is therefore lower
triangular relative to the degree decomposition.
Its quotient matrices are
$F_k=\mathcal{P}_kF_0\mathcal{P}_k^{-1}$, where
$F_0^2=F_0$ and $\|F_k\|\leq\|Q\|$.
If $F_0=0$, all diagonal blocks of $Q$ vanish. For $i\geq j$,
the identity $Q^2=Q$ gives the finite sum
\[
 Q_{ij}=\sum_{h=j}^iQ_{ih}Q_{hj}.
\]
Induction on $i-j$ shows that all blocks vanish, so $Q=0$.
If $F_0=I_r$, apply this argument to $I-Q$ to obtain $Q=I$.
Conversely, a matrix satisfying
\eqref{eq:different-weights-idempotent-criterion} defines the
bounded block diagonal idempotent
\[
 Q=\bigoplus_{k\geq0}\mathcal{P}_kF\mathcal{P}_k^{-1}.
\]
The relation $\mathcal{P}_{k+1}=A_k\mathcal{P}_k$ gives
$QT^*=T^*Q$. This idempotent is nontrivial precisely when $F$
is nontrivial. Strong irreducibility is invariant under adjoints,
which proves the second assertion.

Finally, taking determinants in the quotient identity yields
\[
 \det F_k=\det F_0
 \frac{\det\widetilde{\mathcal{P}}_k}{\det\mathcal{P}_k},
 \qquad
 \|X^{-1}\|^{-r}\leq|\det F_k|\leq\|X\|^r.
\]
This proves \eqref{eq:matrix-shift-determinant-invariant}.
\end{proof}

For the weighted models of Theorem~\ref{thm:different-weights-douglas},
the prescribed degree decomposition identifies the Hilbert space
unitarily with $\ell^2(\mathbb{N}_0;\mathbb{C}^r)$.
Their cumulative matrices are $\mathcal{P}_k=D_k\exp(\ell_kN)$.
Since $\operatorname{tr}N=0$, one has
$\det\mathcal{P}_k=\prod_{i=1}^r\beta_i(k)$.
Consequently, the determinant condition becomes
\begin{equation}\label{eq:different-weights-determinant-invariant}
 0<c\leq
 \frac{\prod_{i=1}^{r}\widetilde\beta_i(k)}
      {\prod_{i=1}^{r}\beta_i(k)}
 \leq C<\infty\qquad(k\geq0).
\end{equation}
The proposition requires no Douglas-property or spectral assumption;
only the displayed bounds on the matrix weights are used.

For a single Jordan chain, the matrix condition
\eqref{eq:different-weights-idempotent-criterion} admits a finite
explicit formulation. Specialize to $N=N_r$ and define
\begin{equation}\label{eq:different-weights-growth-numbers}
 g_{ij}=\sup_{k\geq0}
 \frac{\beta_i(k)}{\beta_j(k)}|\ell_k|^{i-j}
 \in[0,\infty],\qquad 1\leq j<i\leq r.
\end{equation}

\begin{theorem}\label{thm:different-weights-Jordan-SI}
Let $N=N_r$ in Theorem~\ref{thm:different-weights-douglas}.
Then $T$ is strongly irreducible if and only if the only vectors
$d=(d_1,\ldots,d_r)\in\{0,1\}^r$ satisfying
\begin{equation}\label{eq:different-weights-binary-criterion}
 \sum_{h=0}^{i-j}(-1)^h\binom{i-j}{h}d_{j+h}=0
 \quad\text{whenever }1\leq j<i\leq r\text{ and }g_{ij}=\infty
\end{equation}
are $(0,\ldots,0)$ and $(1,\ldots,1)$.
\end{theorem}

\begin{proof}
Choose a nonconstant vector $d\in\{0,1\}^r$ satisfying
\eqref{eq:different-weights-binary-criterion}.
Let $F$ be the diagonal matrix with entries $d_1,\ldots,d_r$.
For $i>j$, direct multiplication of the finite exponential series
gives
\begin{equation}\label{eq:different-weights-diagonal-conjugation}
 \bigl(\exp(zN_r)F\exp(-zN_r)\bigr)_{ij}
 =\frac{z^{i-j}}{(i-j)!}
   \sum_{h=0}^{i-j}(-1)^h\binom{i-j}{h}d_{j+h}.
\end{equation}
The diagonal entries are $d_i$, and the entries above the
diagonal vanish. Conjugation by $D_k$ multiplies the $(i,j)$
entry by $\beta_i(k)/\beta_j(k)$.
If $g_{ij}<\infty$, that entry is bounded at $z=\ell_k$.
If $g_{ij}=\infty$, its coefficient vanishes by
\eqref{eq:different-weights-binary-criterion}.
Thus $\sup_k\|\mathcal{P}_kF\mathcal{P}_k^{-1}\|<\infty$.
Since $F$ is a nontrivial idempotent,
Proposition~\ref{prop:different-weights-matrix-criteria} shows
that $T$ is strongly reducible.

Conversely, suppose that $T$ is strongly reducible.
By Proposition~\ref{prop:different-weights-matrix-criteria},
there is a nontrivial idempotent $F$ for which
$D_k\exp(\ell_kN_r)F\exp(-\ell_kN_r)D_k^{-1}$ is uniformly
bounded. If $(\ell_k)$ is bounded, every $g_{ij}$ is finite,
because the downstream weight ratios are bounded. In this case
every binary vector satisfies
\eqref{eq:different-weights-binary-criterion}, so the claimed
condition fails.

Assume henceforth that $(\ell_k)$ is unbounded. The diagonal
entries of $\exp(\ell_kN_r)F\exp(-\ell_kN_r)$ are unaffected
by conjugation with $D_k$. Each is a polynomial in $\ell_k$
whose values remain bounded. Each polynomial is therefore
constant. These facts force $F$ to be lower triangular.
Indeed, the first diagonal polynomial is
\[
 \sum_{h=0}^{r-1}\frac{(-z)^h}{h!}F_{1,1+h},
\]
so $F_{1,j}=0$ for $j>1$. Suppose inductively that this has been
proved for all rows before row $i$. Their contributions to the
$i$th diagonal entry vanish, and that entry reduces to
\[
 \sum_{h=0}^{r-i}\frac{(-z)^h}{h!}F_{i,i+h}.
\]
Its constancy gives $F_{i,j}=0$ for every $j>i$, completing the
induction.

Write $d_i=F_{ii}$. Idempotence gives $d_i\in\{0,1\}$.
The vector $d$ is nonconstant: a finite lower triangular
idempotent with zero diagonal is nilpotent and hence zero;
applying this to $I_r-F$ handles the case of diagonal entries
all equal to one.
For $i>j$, put $m=i-j$. Since $F$ is lower triangular, the
$(i,j)$ entry of $\exp(zN_r)F\exp(-zN_r)$ is a polynomial of
degree at most $m$, with coefficient of $z^m$ equal to
\begin{equation}\label{eq:different-weights-leading-coefficient}
 \frac1{m!}\sum_{h=0}^{m}(-1)^h\binom{m}{h}d_{j+h}.
\end{equation}
To see this, expand the entry as
\[
 \sum_{a,b\geq0}\frac{(-1)^b z^{a+b}}{a!b!}
 F_{i-a,j+b},
\]
with out-of-range indices omitted. Lower triangularity permits
only $a+b\leq i-j$; equality selects the diagonal entries of
$F$ and gives \eqref{eq:different-weights-leading-coefficient}.

If $g_{ij}=\infty$, choose a subsequence along which
$(\beta_i(k)/\beta_j(k))|\ell_k|^m$ tends to infinity.
The bounded downstream ratio forces $|\ell_k|\to\infty$
along this subsequence. A nonzero coefficient in
\eqref{eq:different-weights-leading-coefficient} would then
dominate all lower-degree terms and contradict the boundedness
of the $(i,j)$ entries of
$\mathcal{P}_kF\mathcal{P}_k^{-1}$.
Thus that coefficient vanishes whenever $g_{ij}=\infty$.
The nonconstant vector $d$ satisfies
\eqref{eq:different-weights-binary-criterion}, proving the
converse.
\end{proof}

The next corollary describes a particular form of strong
reducibility: similarity to the direct sum of all the original
rank-one diagonal blocks.

\begin{corollary}
\label{cor:different-weights-complete-splitting}
For the model with \(N=N_r\), the following conditions are equivalent:
\begin{enumerate}[label=\textup{(\roman*)}]
\item \(g_{ij}<\infty\) for every \(1\leq j<i\leq r\).
\item \(T\) is similar to the direct sum of the original diagonal
operators \(M_z^*\) on \(\mathcal{H}_{\beta_i}\), \(1\leq i\leq r\).
\item \(T\) is similar to a direct sum of \(r\) operators in
\(B_1(\mathbb{D})\).
\end{enumerate}
Whenever these conditions hold, \(T\) is strongly reducible.
\end{corollary}

\begin{proof}
Assume \textup{(i)} and put
\(U_k=D_k\exp(\ell_kN_r)D_k^{-1}\).
Its diagonal entries are one, and its entries below the diagonal are
\[
 (U_k)_{ij}=\frac{\beta_i(k)}{\beta_j(k)}
             \frac{\ell_k^{i-j}}{(i-j)!}.
\]
The inverse has the same expression with \(-\ell_k\).
Thus \(U=\bigoplus_{k\geq0}U_k\) is bounded and invertible.
Since \(\mathcal{P}_k=U_kD_k\),
\[
 A_k=U_{k+1}(D_{k+1}D_k^{-1})U_k^{-1}.
\]
This proves \textup{(ii)}, which implies \textup{(iii)} by
Lemma~\ref{lem:weighted-rank-one}.

Suppose \textup{(iii)} holds. The direct-sum representation provides
\(r\) mutually annihilating idempotents \(Q_s\) commuting with \(T^*\)
and summing to \(I\). On the degree-zero range quotient they
induce idempotents \(F_s\) of rank one, because each rank-one
factor has a one-dimensional quotient by the range of its adjoint.
If some \(g_{ij}=\infty\), then \(\ell\) is unbounded.
The diagonal-polynomial argument in the proof of
Theorem~\ref{thm:different-weights-Jordan-SI} makes every \(F_s\)
lower triangular. Each has a diagonal equal to one standard basis
vector, and \(\sum_sF_s=I_r\) shows that all standard basis vectors
occur. Choose the one with its nonzero diagonal entry in position
\(j\). Formula~\eqref{eq:different-weights-leading-coefficient}
gives the nonzero leading coefficient \(1/(i-j)!\) in position
\((i,j)\), contradicting boundedness of
\(\mathcal{P}_kF_s\mathcal{P}_k^{-1}\) when \(g_{ij}=\infty\).
Thus all \(g_{ij}\) are finite, proving \textup{(i)}.
\end{proof}

\begin{corollary}
\label{cor:different-weights-adjacent-growth}
For the weighted Jordan model, the conditions
\[
 \sup_{k\geq0}\frac{\beta_{j+1}(k)}{\beta_j(k)}|\ell_k|
 =\infty\qquad(1\leq j<r)
\]
imply strong irreducibility.
\end{corollary}

\begin{proof}
The equations in \eqref{eq:different-weights-binary-criterion}
for $i=j+1$ give $d_j=d_{j+1}$. Under the stated hypotheses,
all entries of $d$ are therefore equal.
Apply Theorem~\ref{thm:different-weights-Jordan-SI}.
\end{proof}

\begin{corollary}
\label{cor:different-weights-rank-three}
For the weighted Jordan model with $r=3$,
\[
 T\text{ is strongly irreducible}
 \quad\Longleftrightarrow\quad
 g_{31}=\infty
 \ \text{or}\
 \bigl(g_{21}=\infty\text{ and }g_{32}=\infty\bigr).
\]
\end{corollary}

\begin{proof}
The three possible equations in
\eqref{eq:different-weights-binary-criterion} are
$d_1-d_2=0$, $d_2-d_3=0$, and $d_1-2d_2+d_3=0$.
For binary entries, the last equation by itself forces
$d_1=d_2=d_3$. If that equation is absent, both of the first
two equations are necessary and sufficient to force equality
of all three entries. Apply
Theorem~\ref{thm:different-weights-Jordan-SI}.
\end{proof}

\begin{example}\label{ex:different-weights-rank-three-growth}
Let $r=3$, $N=N_3$, and
\[
 \beta_1(k)=(k+1)^{-1/2},\qquad
 \beta_2(k)=\beta_3(k)
 =\frac{(k+1)^{-1/2}}{1+\log(k+1)},\qquad
 \ell_k=\log(k+1).
\]
These weights satisfy the hypotheses of
Theorem~\ref{thm:different-weights-douglas}. Here
\[
 g_{21}=1,\qquad g_{32}=\infty,\qquad g_{31}=\infty.
\]
Consequently, the resulting rank-three operator has the Douglas
property and is strongly irreducible, although one adjacent
growth condition in
Corollary~\ref{cor:different-weights-adjacent-growth} fails.
This shows why higher powers of $\ell_k$ enter the exact
criterion in higher rank.
\end{example}

\begin{proposition}\label{prop:weighted-diagonals-and-flag}
Let $T$ be a model from
Theorem~\ref{thm:different-weights-douglas}, with diagonal
operators $T_i=(M_z^*,\mathcal{H}_{\beta_i})$.
For any $i,j$, one has $T_i\sim T_j$ if and only if
\begin{equation}\label{eq:diagonal-weight-similarity}
 0<c\leq\frac{\beta_i(k)}{\beta_j(k)}\leq C<\infty
 \qquad(k\geq0)
\end{equation}
for some constants $c,C$.

If $N=N_r$ and $C_{i+1,i}$ is the $(i+1,i)$ block of $T^*$,
then, for each $1\leq i<r$,
\[
 C_{i+1,i}T_i^*=T_{i+1}^*C_{i+1,i}
 \quad\Longleftrightarrow\quad
 \ell_{k+2}-2\ell_{k+1}+\ell_k=0\quad(k\geq0).
\]
Under \eqref{eq:dyadic-oscillation}, these conditions are equivalent
to $\ell_k=0$ for every $k$.
\end{proposition}

\begin{proof}
If $T_i\sim T_j$, there is a
bounded invertible operator $X:\mathcal{H}_{\beta_i}
\to\mathcal{H}_{\beta_j}$ satisfying $XT_i^*=T_j^*X$.
By Lemma~\ref{lem:weighted-rank-one}, $X$ maps the subspace of
functions vanishing to order at least $k$ at zero onto the
corresponding subspace in the target. Its induced maps on the
one-dimensional consecutive quotients are scalars $x_k$ satisfying
\[
 \|X^{-1}\|^{-1}\leq |x_k|\leq\|X\|,\qquad
 x_{k+1}\frac{\beta_i(k+1)}{\beta_i(k)}
 =\frac{\beta_j(k+1)}{\beta_j(k)}x_k.
\]
Since $\beta_i(0)=\beta_j(0)=1$, it follows that
\[
 x_k=x_0\frac{\beta_j(k)}{\beta_i(k)}.
\]
The bounds on $x_k$ imply \eqref{eq:diagonal-weight-similarity}.
Conversely, that condition makes the identity map
$f\mapsto f$ from $\mathcal{H}_{\beta_i}$ onto
$\mathcal{H}_{\beta_j}$ bounded and invertible. It intertwines
multiplication by $z$ on these two spaces, so taking adjoints proves
$T_i\sim T_j$.

For the second assertion, put $N=N_r$ and
$e_{i,k}=z^k/\beta_i(k)$. Formula~\eqref{eq:general-rank-shift}
gives
\[
 C_{i+1,i}e_{i,k}
 =\frac{\beta_{i+1}(k+1)}{\beta_i(k)}
  (\ell_{k+1}-\ell_k)e_{i+1,k+1}.
\]
Applying this formula before and after the diagonal forward
shifts gives
\begin{equation}\label{eq:general-adjacent-flag-defect}
 \bigl(C_{i+1,i}T_i^*-T_{i+1}^*C_{i+1,i}\bigr)e_{i,k}
 =\frac{\beta_{i+1}(k+2)}{\beta_i(k)}
  (\ell_{k+2}-2\ell_{k+1}+\ell_k)e_{i+1,k+2}.
\end{equation}
All weight factors are nonzero, so the asserted equivalence
follows. Vanishing second differences mean that
$\ell_k=\ell_0+k(\ell_1-\ell_0)$.
Since \eqref{eq:dyadic-oscillation} includes $\ell_0=0$, this is
$\ell_k=k\ell_1$. Applying the same condition to $j=2k+1$
gives $(k+1)|\ell_1|\leq M_\ell$ for every $k$, and hence
$\ell_1=0$. The converse is immediate.
\end{proof}

\subsection{Logarithmic families in arbitrary finite rank}
\label{subsec:arithmetic-logarithmic-family}
The following construction uses a uniform estimate for logarithmic moments.
\begin{lemma}\label{lem:uniform-logarithmic-moments}
For $0<\delta\leq1/2$, let
$q_\delta(k)=\delta^2(k+1)(1-\delta)^k$, $k\geq0$.
Then $\sum_{k\geq0}q_\delta(k)=1$, and for every real $M\geq0$,
\begin{equation}\label{eq:higher-rank-log-moments}
 \sup_{0<\delta\leq1/2}
 \sum_{k\geq0}q_\delta(k)
 \bigl(1+|\log(\delta(k+1))|\bigr)^M<\infty.
\end{equation}
Moreover, the mass of the interval
\(\delta^{-1}\leq k+1\leq2\delta^{-1}\) is bounded below by
a positive constant independent of \(\delta\).
\end{lemma}

\begin{proof}
The normalization follows from
$\sum_{k\geq0}(k+1)t^k=(1-t)^{-2}$.
Put $n=k+1$ and $x=\delta n$. Since
$(1-\delta)^{n-1}\leq e^{\delta}e^{-\delta n}$, each summand in
\eqref{eq:higher-rank-log-moments} is at most
\[
 e^{1/2}\delta x e^{-x}(1+|\log x|)^M.
\]
For $j\geq0$, consider the mesh points $x=\delta n$ in
$(2^{-j-1},2^{-j}]$. If this interval contains a mesh point,
then $\delta\leq2^{-j}$, and it contains at most
$2\cdot2^{-j}/\delta$ mesh points. The sum over the interval is
therefore at most $C_M2^{-2j}(1+j)^M$.
For $m\geq1$, the interval $(m,m+1]$ contains at most $2/\delta$
mesh points, and the corresponding sum is at most
\[
 C_M(m+1)e^{-m}(1+\log(m+1))^M.
\]
These intervals cover $(0,\infty)$. Summing the two bounds proves
the assertion, since both series converge and their bounds are
independent of $\delta$.

For the last assertion, \(\log(1-\delta)\geq-2\delta\).
If \(\delta^{-1}\leq k+1\leq2\delta^{-1}\), then
\(q_\delta(k)\geq e^{-4}\delta\).
There are at least \((2\delta)^{-1}\) integers in this interval,
so its mass is at least \(e^{-4}/2\).
\end{proof}

Fix an integer $r\geq2$. For $a,h\geq0$ and $1\leq i\leq r$, put
\begin{equation}\label{eq:arithmetic-logarithmic-weights}
 \beta_i(k)=(k+1)^{-1/2}
 (1+\log(k+1))^{-a-(i-1)h},\qquad
 \ell_k=\log(k+1).
\end{equation}
Set $D_k=\operatorname{diag}(\beta_1(k),\ldots,\beta_r(k))$.
Denote by $T_{r,a,h}$ the unequal-weight model with cumulative
matrices
\[
 \mathcal{P}_k=D_k\exp(\ell_kN_r).
\]
In the orthonormal degree decomposition, its adjoint is the block
forward shift with weights
$\mathcal{P}_{k+1}\mathcal{P}_k^{-1}$.
When $h=0$, all diagonal weights coincide; positive $h$ gives
different logarithmic weights on successive components.

\begin{theorem}\label{thm:arithmetic-logarithmic-family}
For every integer $r\geq2$ and all $a,h\geq0$, the operator
$T_{r,a,h}$ belongs to $B_r(\mathbb{D})$, has the Douglas property,
and is weakly homogeneous. It is strongly irreducible if and only
if $h<1$. If $h\geq1$, then it is strongly reducible and
\[
 T_{r,a,h}\sim\bigoplus_{i=1}^r
       (M_z^*,\mathcal{H}_{\beta_i}).
\]
For fixed $r$, two members $T_{r,a,h}$ and $T_{r,a',h'}$ are
similar if and only if $(a,h)=(a',h')$.
If $(a,h)\ne(0,0)$, then $T_{r,a,h}$ is not similar to any
homogeneous operator.

Consequently, for every fixed $r\geq2$ and $a\geq0$, the family
$\{T_{r,a,h}:0<h<1\}$ consists of uncountably many pairwise
nonsimilar strongly irreducible weakly homogeneous operators
with the Douglas property, none similar to a homogeneous operator.
\end{theorem}

\begin{proof}
Put \(p_i=a+(i-1)h\). The adjacent weight ratio is
\[
 \frac{\beta_i(k+1)}{\beta_i(k)}
 =\sqrt{\frac{k+1}{k+2}}
 \left(1+
 \frac{\log(1+(k+1)^{-1})}{1+\log(k+1)}\right)^{-p_i}.
\]
Using \(1-\sqrt{(k+1)/(k+2)}\leq1/(k+2)\),
\(1-(1+t)^{-p_i}\leq p_it\) for \(t\geq0\), and
\(\log(1+(k+1)^{-1})\leq1/(k+1)\), we obtain
\[
 (k+1)\left|\frac{\beta_i(k+1)}{\beta_i(k)}-1\right|
 \leq1+p_i.
\]
If $i\geq j$, then
$\beta_i(k)/\beta_j(k)=(1+\ell_k)^{-(i-j)h}\leq1$.
The sequence $\ell$ has dyadic oscillation at most $\log2$.
Thus the hypotheses of Theorem~\ref{thm:different-weights-douglas}
hold, proving the Cowen--Douglas assertion and the Douglas property.
Weak homogeneity follows by taking Blaschke products of degree one.

For every \(1\leq j<r\),
\[
 \frac{\beta_{j+1}(k)}{\beta_j(k)}\ell_k
 =\frac{\ell_k}{(1+\ell_k)^h}.
\]
If \(0\leq h<1\), this tends to infinity, so
Corollary~\ref{cor:different-weights-adjacent-growth} proves
strong irreducibility. If \(h\geq1\), then
\[
 \frac{\beta_i(k)}{\beta_j(k)}\ell_k^{i-j}
 =\left(\frac{\ell_k}{(1+\ell_k)^h}\right)^{i-j}\leq1
 \qquad(i>j).
\]
Corollary~\ref{cor:different-weights-complete-splitting} gives
the displayed direct-sum representation, so the operator is
strongly reducible. This also proves necessity of \(h<1\)
for strong irreducibility.
Write \(L_k=1+\ell_k\).

To distinguish the parameters, observe that
\begin{equation}\label{eq:arithmetic-logarithmic-invariants}
 \det\mathcal{P}_k
 =(k+1)^{-r/2}L_k^{-ra-h r(r-1)/2},\qquad
 \|\mathcal{P}_k^{-1}\|
 \asymp(k+1)^{1/2}L_k^{a+(r-1)\max\{1,h\}}
 \quad(k\to\infty).
\end{equation}
For the norm estimate, the nonzero entries of
$\mathcal{P}_k^{-1}=\exp(-\ell_kN_r)D_k^{-1}$ are
\[
 (\mathcal{P}_k^{-1})_{ij}
 =(k+1)^{1/2}
 \frac{(-\ell_k)^{i-j}}{(i-j)!}
 L_k^{a+(j-1)h},\qquad i\geq j.
\]
Since $\ell_k\asymp L_k$ as $k\to\infty$, the largest exponent
is $a+r-1$ when $h\leq1$, attained at $(i,j)=(r,1)$,
and $a+(r-1)h$ when $h\geq1$, attained at $(r,r)$.
In a fixed finite dimension, the largest absolute entry and the
matrix norm are comparable, proving the estimate.

Suppose that two models are similar. Their induced quotient
matrices satisfy
$F_k\mathcal{P}_k=\widetilde{\mathcal{P}}_kF_0$, with $F_k$
and $F_k^{-1}$ uniformly bounded. Hence the determinants of the
cumulative matrices have comparable moduli.
The identity
\(\mathcal{P}_k^{-1}=F_0^{-1}\widetilde{\mathcal{P}}_k^{-1}F_k\)
also makes their inverse norms comparable.
The two exponents in
\eqref{eq:arithmetic-logarithmic-invariants} must therefore agree.
Strong irreducibility rules out the case in which exactly one of
$h,h'$ is less than one. If both are less than one, the norm
exponent first gives $a=a'$, and the determinant exponent gives
$h=h'$. If both are at least one, equality of the exponents gives
\[
 a+(r-1)h=a'+(r-1)h',\qquad
 a+\frac{r-1}{2}h=a'+\frac{r-1}{2}h',
\]
and again $(a,h)=(a',h')$. The converse is immediate.

It remains to exclude homogeneous similarity.
In the orthonormal degree coordinates, the
degree-$k$ coefficient of a holomorphic eigenframe is
\[
 w^k(\mathcal{P}_k^{-1})^*c
 =w^kD_k^{-1}\exp(-\ell_kN_r^*)c,
 \qquad c\in\mathbb{C}^r.
\]
The polynomial coefficient growth ensures local uniform convergence,
the shift recurrence verifies the eigenvalue equation, and the
degree-zero coefficient $c$ gives pointwise injectivity.
Its Gram matrix is therefore
\[
 G(w)=\sum_{k\geq0}(k+1)|w|^{2k}
 \exp(-\ell_kN_r)
 \operatorname{diag}(L_k^{2p_1},\ldots,L_k^{2p_r})
 \exp(-\ell_kN_r^*).
\]
We claim that
\begin{equation}\label{eq:arithmetic-logarithmic-gram-growth}
 \det G(w)\asymp
 (1-|w|^2)^{-2r}
 \left(1+\log\frac1{1-|w|^2}\right)^{2ra+h r(r-1)}.
\end{equation}

Let $\delta=1-|w|^2$, $\tau=\log(1/\delta)$, $R=1+\tau$,
and $H_R=\operatorname{diag}(R^{p_1},\ldots,R^{p_r})$.
Assume $0<\delta\leq1/2$, and set
$u_k=\ell_k-\tau$ and
$q_\delta(k)=\delta^2(k+1)(1-\delta)^k$.
Then $\sum_kq_\delta(k)=1$ and
\[
 \delta^2H_R^{-1}\exp(\tau N_r)G(w)
    \exp(\tau N_r^*)H_R^{-1}
 =\sum_{k\geq0}q_\delta(k)V_kV_k^*,
\]
where, since $H_R^{-1}N_rH_R=R^{-h}N_r$,
\[
 V_k=\exp(-u_kR^{-h}N_r)
 \operatorname{diag}\left(
 \left(\frac{R+u_k}{R}\right)^{p_1},\ldots,
 \left(\frac{R+u_k}{R}\right)^{p_r}\right).
\]
Here $R^{-h}\leq1$, $R+u_k=L_k>0$, and $p_i\geq0$.
Consequently,
$\|V_k\|\leq C_r(1+|u_k|)^{r-1+p_r}$.
Lemma~\ref{lem:uniform-logarithmic-moments}, with
$M=2r-2+2p_r$, shows that the normalized Gram matrix is bounded
above by a constant multiple of $I_r$.
For the lower bound, restrict the sum to
$\delta^{-1}\leq k+1\leq2\delta^{-1}$.
On this set $0\leq u_k\leq\log2$, the inverses of the
exponential factors are uniformly bounded, and the diagonal
factors are at least one. Thus $V_kV_k^*\geq cI_r$ there.
Its $q_\delta$-mass has a uniform positive lower bound by
Lemma~\ref{lem:uniform-logarithmic-moments}. We obtain
\[
 cI_r\leq
 \delta^2H_R^{-1}\exp(\tau N_r)G(w)
    \exp(\tau N_r^*)H_R^{-1}
 \leq CI_r.
\]
Taking determinants, and using
$\det\exp(\tau N_r)=1$ and
$\det H_R=R^{ra+h r(r-1)/2}$, proves
\eqref{eq:arithmetic-logarithmic-gram-growth}.

Finally, assume $(a,h)\ne(0,0)$ and suppose that
$Q=XT_{r,a,h}X^{-1}$ is homogeneous, with $X$ bounded and
invertible. Let $\gamma(w)$ denote the holomorphic eigenframe
constructed above, and let $G_Q(w)$ be the Gram matrix of
$X\gamma(w)$. Since $Q\in B_r(\mathbb{D})$, this is a frame
of its eigenspace bundle, and
\[
 \|X^{-1}\|^{-2r}\det G(w)
 \leq\det G_Q(w)\leq\|X\|^{2r}\det G(w).
\]
Set
\[
 F_Q(w)=\partial_w\partial_{\overline w}\log\det G_Q(w).
\]
Changing the holomorphic frame adds the logarithm of the squared
modulus of a nonvanishing holomorphic determinant to
$\log\det G_Q$; its mixed derivative vanishes. Thus $F_Q$ is
independent of the frame. The unitary equivalences expressing
homogeneity and the chain rule give
\[
 F_Q(w)=|\varphi'(w)|^2F_Q(\varphi(w))
 \qquad\bigl(\varphi\in\operatorname{Aut}(\mathbb{D})\bigr).
\]
Choose an automorphism taking $w$ to zero. Its derivative at $w$
has modulus $(1-|w|^2)^{-1}$, so
\[
 F_Q(w)=b(1-|w|^2)^{-2},\qquad b=F_Q(0)\in\mathbb{R}.
\]
Since
$\partial_w\partial_{\overline w}\log(1/(1-|w|^2))
=(1-|w|^2)^{-2}$, it follows that
\[
 \log\det G_Q(w)=b\log\frac1{1-|w|^2}+u(w),
\]
where $u$ is real harmonic on $\mathbb{D}$.
Take logarithms in the determinant comparison, average over
$|w|=\rho$, and use the mean-value property of $u$ and
\eqref{eq:arithmetic-logarithmic-gram-growth}. This yields
\[
 2r\log\frac1{1-\rho^2}
 +(2ra+h r(r-1))
  \log\left(1+\log\frac1{1-\rho^2}\right)
 =b\log\frac1{1-\rho^2}+O(1)
 \qquad(\rho\uparrow1).
\]
Comparison of the leading terms forces $b=2r$.
The coefficient $2ra+h r(r-1)$ is positive for $r\geq2$ and
$(a,h)\ne(0,0)$, leaving an unbounded term on the left.
This contradiction proves the final assertion.
\end{proof}

The weak homogeneity in Theorem~\ref{thm:arithmetic-logarithmic-family}
follows from the full Douglas property. Ghara's constructions use
intertwining conditions for flag and jet models, including bounded
weighted composition operators \cite[Theorem~2.9]{Ghara2020}.
The obstruction to homogeneous similarity above is related to
Ghara's scalar kernel-growth method
\cite[Theorem~5.3 and Corollary~5.4]{Ghara2020};
here the determinant of a rank-\(r\) Gram matrix and its circular
means provide the required invariant.

For the logarithmic family $T_{r,a,h}$, one has
\[
 \frac{\beta_j(k)}{\beta_i(k)}
 =(1+\log(k+1))^{-(j-i)h}\longrightarrow0
 \qquad(i<j,\ h>0).
\]
Thus its diagonal rank-one operators are pairwise nonsimilar
when $h>0$ and coincide under the canonical identifications
when $h=0$. Moreover, $\ell_k=\log(k+1)$ gives
\[
 \ell_{k+2}-2\ell_{k+1}+\ell_k
 =\log\frac{(k+1)(k+3)}{(k+2)^2}
 =\log\left(1-\frac1{(k+2)^2}\right)<0.
\]
Hence $C_{i+1,i}T_i^*\ne T_{i+1}^*C_{i+1,i}$ for every $1\leq i<r$.
Taking adjoints gives
$T_iC_{i+1,i}^*\ne C_{i+1,i}^*T_{i+1}$, which is precisely
the failure of the adjacent flag relation in the displayed
decomposition.

This conclusion concerns the specified component decomposition
only. It does not exclude another flag representation of the
same operator, or similarity to an operator admitting a flag
representation.

\subsection{Comparison with Hardy-space models}
\label{subsec:higher-Hardy-comparison}

The cumulative determinant distinguishes the weighted construction
from Hardy-space matrix shifts with arbitrary bounded lower
triangular weights whose diagonal entries are one.
Fix $r\geq2$ and a sequence of lower triangular matrices
$U_k\in M_r(\mathbb{C})$ such that
\[
 (U_k)_{ii}=1\quad(1\leq i\leq r),\qquad
 \sup_{k\geq0}\|U_k\|<\infty.
\]
Define $H_U$ on $H^2(\mathbb{D})\otimes\mathbb{C}^r$ by
\begin{equation}\label{eq:higher-Hardy-model}
 H_U^*(z^k\otimes x)=z^{k+1}\otimes U_kx,
 \qquad x\in\mathbb{C}^r.
\end{equation}

\begin{lemma}\label{lem:higher-Hardy-model}
The operator $H_U$ is bounded, belongs to
$B_r(\mathbb{D})$, and has spectrum $\overline{\mathbb{D}}$.
Its matrix weights have uniformly bounded inverses. Moreover,
\[
 \operatorname{Ran}(H_U^*)^k
 =\bigoplus_{j\geq k}(z^j\otimes\mathbb{C}^r),
 \qquad \det\mathcal{P}_k=1,
\]
where $\mathcal{P}_0=I_r$ and
$\mathcal{P}_k=U_{k-1}\cdots U_0$ for $k\geq1$.
\end{lemma}

\begin{proof}
Boundedness follows directly from the uniform bound on $U_k$.
Since $(U_k-I_r)^r=0$,
\[
 U_k^{-1}=\sum_{m=0}^{r-1}(-1)^m(U_k-I_r)^m.
\]
The inverse matrices are therefore uniformly bounded. This
also proves the asserted description of the ranges.
Relative to the decomposition into the $r$ Hardy-space
components, $H_U$ is upper triangular with every diagonal
entry equal to $M_z^*$. Since the Hardy backward shift belongs
to $B_1(\mathbb{D})$ and has spectrum $\overline{\mathbb{D}}$,
repeated application of Lemma~\ref{lem:triangular-CD} proves
the Cowen--Douglas and spectral assertions.
Finally, each $U_k$ has determinant one, and hence so does
every cumulative matrix $\mathcal{P}_k$.
\end{proof}

\begin{remark}\label{rem:higher-Hardy-exponential-models}
This Hardy class includes, up to a constant change of basis,
all exponential models with bounded successive differences.
More precisely, let $N\in M_r(\mathbb{C})$ be any nilpotent
matrix and let $\eta_0=0$ and
$\sup_k|\eta_{k+1}-\eta_k|<\infty$. The operator defined by
\[
 H_{r,\eta,N}^*(z^k\otimes x)
 =z^{k+1}\otimes
 \exp\bigl((\eta_{k+1}-\eta_k)N\bigr)x
\]
is similar to a model \eqref{eq:higher-Hardy-model}: a fixed
change of basis puts $N$ in strictly lower triangular form,
after which the matrix weights are lower triangular with
diagonal entries one and are uniformly bounded.
Their cumulative matrices are $\exp(\eta_kN)$, with
determinant one. Only bounded successive differences of $\eta$ are required.
\end{remark}

\begin{proposition}\label{prop:different-weights-not-Hardy}
Let $T$ be a weighted model from
Theorem~\ref{thm:different-weights-douglas}.
If the positive sequence $\prod_{i=1}^r\beta_i(k)$ is not
bounded above and away from zero, then $T$ is not similar to
any Hardy-space model \eqref{eq:higher-Hardy-model} of the same
rank.
\end{proposition}

\begin{proof}
For $T$, the cumulative matrices satisfy
$\det\mathcal{P}_k=\prod_{i=1}^r\beta_i(k)$.
For every Hardy-space model in
\eqref{eq:higher-Hardy-model}, Lemma~\ref{lem:higher-Hardy-model}
gives cumulative determinant equal to one.
Both models have uniformly bounded and uniformly invertible
matrix weights. The determinant condition in
Proposition~\ref{prop:different-weights-matrix-criteria} would
therefore require constants $c,C>0$ such that
\[
 c\leq\prod_{i=1}^r\beta_i(k)\leq C
 \qquad(k\geq0)
\]
if the two operators were similar. This contradicts the stated
hypothesis.
\end{proof}

\begin{corollary}\label{cor:arithmetic-not-Hardy}
For every $r\geq2$ and $a,h\geq0$, the operator $T_{r,a,h}$
of Theorem~\ref{thm:arithmetic-logarithmic-family} is not similar
to any Hardy-space model \eqref{eq:higher-Hardy-model}.
\end{corollary}

\begin{proof}
For the weights in
\eqref{eq:arithmetic-logarithmic-weights},
\[
 \prod_{i=1}^r\beta_i(k)
 =(k+1)^{-r/2}
 (1+\log(k+1))^{-ra-h r(r-1)/2}\longrightarrow0.
\]
Apply Proposition~\ref{prop:different-weights-not-Hardy}.
\end{proof}

\begin{example}\label{ex:higher-Hardy-Douglas}
For \(r\geq2\), take \(\beta_i(k)=1\) for all \(i,k\),
\(N=N_r\), and \(\ell_k=\log(k+1)\).
The resulting adjoint has weights
\[
 U_k=\exp\left(\log\frac{k+2}{k+1}\,N_r\right).
\]
Theorem~\ref{thm:different-weights-douglas} gives the Douglas
property, and Corollary~\ref{cor:different-weights-adjacent-growth}
gives strong irreducibility.
Thus the Hardy-space comparison class itself contains strongly
irreducible positive examples in every rank at least two.
\end{example}

\end{document}